\documentclass[a4paper,12pt,reqno]{amsart}
\usepackage{geometry}
\usepackage[utf8]{inputenc}
\usepackage{upgreek}
\usepackage{amsmath, mathtools, esint, dsfont, amssymb, enumitem}
\usepackage[natbib=true, style=numeric, sorting=nyvt]{biblatex}
\usepackage[colorlinks, allcolors=black]{hyperref}
\numberwithin{equation}{section}
\newtheorem{theorem}{Theorem}
\newtheorem{conjecture}{Conjecture}
\newtheorem*{xremark}{Remark}

\newtheorem{proposition}{Proposition}
\newtheorem{lemma}{Lemma}[section]
\newtheorem{soz}{Zeros Result}
\newtheorem{pn}{Prime Number Result}

\newtheoremstyle{manualtheorem}
  {}         
  {}         
  {\itshape}
  {}
  {\bfseries}
  {.}
  { }
  {\thmname{#1}\thmnote{ #3}}
\theoremstyle{manualtheorem}
\newtheorem*{xproposition}{Proposition}

\newcommand{\N}{\mathbb{N}}
\newcommand{\R}{\mathbb{R}}

\newcommand{\Z}{\mathbb{Z}}

\newcommand{\e}{\mathrm{e}}
\newcommand*\conj[1]{\overline{#1}}
\begin{document}
\begin{abstract}
Under the Generalised Riemann hypothesis, we show that the Riemann zeta function can attain extreme values very close to its zeros. The proof is self-contained except for classical results, and in particular we make use of the Landau--Gonek formula and an analogous twisted version of this formula. A special case of this latter formula also appears in recent work of Durkan, Hughes, and Pearce-Crump.
\end{abstract}
\author{Seth Hardy}
\title{Extreme values of the Riemann zeta function near zeros}
\address{Mathematical Institute, Andrew Wiles Building, Radcliffe Observatory Quarter, Woodstock Rd, Oxford OX2 6QW, UK}
\email{hardy@maths.ox.ac.uk}
\date{\today}
\maketitle
\section{Introduction}
\subsection{Background and main result}
In this article, we will be interested in large values of the Riemann zeta function, $\zeta (s)$, that occur near its zeros on the critical line $\mathrm{Re} (s) = 1/2$. We will assume the Riemann hypothesis, which states that all of the ``non-trivial'' zeros of $\zeta(s)$ lie on this line. When $\mathrm{Re} (s) > 1 $, the Riemann zeta function can be represented as a product over primes
\[
\zeta (s) = \prod_{p} {\biggl( 1 - \frac{1}{p^s} \biggr)}^{-1},
\]
known as the Euler product for the Riemann zeta function. This formula fails to hold when $\mathrm{Re} (s) < 1$, and in this region, the zeros must be taken into account. For example, we have the Hadamard product representation
\[
\zeta (s) = \frac{e^{A+Bs}}{s (s-1) \Gamma (s/2)} \prod_{\rho} \biggl( 1 - \frac{s}{\rho} \biggr) e^{s/\rho},
\]
for some constants $A, B$, where the product ranges over the non-trivial zeros of the Riemann zeta function, that is, those zeros with real part between zero and one (see~\cite[Chapter~8]{Davenport}). Assuming the Riemann hypothesis, a beautiful formula of~\citet{HKGhybrid} shows that the Riemann zeta function can be approximated by a hybrid Euler--Hadamard product, specifically that for $t \in [T,2T]$ and $X = e^{\sqrt{\log T}} $, say, we have the approximation
\[
\zeta (1/2 + it) \approx \prod_{p \leq X} {\biggl( 1 - \frac{1}{p^{1/2 + it}} \biggr)}^{-1} \prod_{\gamma : | t - \gamma | \leq 1 / \log X} \bigl( i (t - \gamma) e^{c} \log X \bigr),
\]
where the second product ranges over the ordinates $\gamma$ of the non-trivial zeros, and $c$ is the Euler--Mascheroni constant. Taking logarithms and using the fact that there are typically $\ll \frac{\log T}{\log X} = \sqrt{\log T}$ terms in the product over the zeros, the formula suggests that for typical $t \in [T,2T]$, we might have
\[
\log | \zeta (1/2 + it) | \approx \mathrm{Re} \Biggl( \sum_{p \leq X} \frac{1}{p^{1/2 + it}} \Biggr) + O \bigl( \sqrt{\log T} \bigr) .
\]
By modelling ${(p^{-it})}_{p \text{ prime}}$ as independent random variables uniformly distributed on the complex unit circle, the first term on the right-hand side is distributed like a Gaussian with mean $0$ and variance $\sim \frac{1}{2} \log \log X$. Assuming that the maximum over $t \in [T,2T]$ corresponds to a maximum of $\approx T$ independent draws of this Gaussian, we arrive at the following conjecture:
\begin{conjecture}[\citet{FarmerGonekHughes}]
We have
\[
\max_{t \in [T,2T]} | \zeta (1/2 + it) | = \exp \biggl( \bigl( 1 + o (1) \bigr) \sqrt{ \frac{1}{2} \log T \log \log T} \biggr) .
\]
\end{conjecture}
Towards this conjecture,~\citet[Theorem~2]{MontgomeryExtreme} was able to prove, assuming the Riemann hypothesis, that we have
\[
| \zeta (1/2 + it) | \geq \exp \left( \frac{1}{20} \sqrt{ \frac{\log t}{\log \log t}} \right) ,
\]
for arbitrarily large $t$, and the assumption of the Riemann hypothesis was removed (with changes to the constant $\frac{1}{20}$) by~\citet{BalRam}. Later progress came in the landmark work of~\citet{SoundararajanRes} (discussed below), where it was shown that the constant $\frac{1}{20}$ in Montgomery's result can be taken to be arbitrarily close to $1$, without using the Riemann hypothesis. More recently, building on the earlier work of~\citet{Aistleitner},~\citet{BondarenkoSeip} improved these results by a factor of $\sqrt{\log \log \log T}$ in the exponent; the constant in their work has since been improved by de la~\citet{BretTen} by inputting stronger results on Gál (or GCD) sums. 

In the aforementioned work of~\citet{SoundararajanRes} (in addition to the subsequent works), large values are produced using the ``resonance method'', which we explain in the following section. Pertinent to our work, an important application of the resonance method comes from~\citet[Theorem~1.2]{NgExtremeDeriv}, who showed that there exist arbitrarily large values of $\gamma$ (again, denoting the imaginary part of the non-trivial zeros $\rho$) such that
\[
|\zeta' (\rho)| \gg \exp \Biggl( \biggl( \frac{1}{\sqrt{2}} - \varepsilon \biggr) \sqrt{\frac{\log \gamma}{\log \log \gamma}} \Biggr),
\]
under the assumption of the Riemann hypothesis and an enlarged zero-free region for Dirichlet $L$-functions. The result suggests that we may still be able to find extreme values of the Riemann zeta function in close proximity to its zeros. Conditionally on the Generalised Riemann hypothesis, the main result of this paper confirms this suggestion in a strong quantitative sense.
\begin{theorem}\label{t:main}
Let $\gamma$ denote the ordinates of the non-trivial zeros of the Riemann zeta function, and assume the Generalised Riemann hypothesis for Dirichlet $L$-functions (including the Riemann zeta function). For sufficiently small $\varepsilon > 0$, we have
\[
\max_{\gamma \in [T,2T]} \bigl| \zeta \bigl(1/2 + i (\gamma + \delta) \bigr) \bigr| \gg |\delta| \exp \Biggl( \biggl( \frac{1}{\sqrt{5}} - \varepsilon \biggr) \sqrt{\frac{\log T}{\log \log T}} \Biggr),
\]
uniformly for 
\[
\exp \Biggl( - \biggl( \frac{1}{\sqrt{5}} - \varepsilon \biggr) \sqrt{\frac{\log T}{\log \log T}} \Biggr) \leq |\delta| \leq \frac{1}{\log T \log \log T}.
\] 
\end{theorem}
It may be surprising to some readers that both our result and the result of~\citet{NgExtremeDeriv} assume zero-free regions for more general $L$-functions, despite the fact that we are only working with the Riemann zeta function. A nice advantage of our proof, which we outline in the following subsection, is that it illuminates the reason for this, in addition to the factor $\frac{1}{\sqrt{2}}$ that appears in the result of~\citet{NgExtremeDeriv}. Indeed, with some more work, one may be able to improve the factor of $\frac{1}{\sqrt{5}}$ in our result to $\frac{1}{\sqrt{2}}$. For other results such as moments of the zeta function near zeros, and for estimates on the frequency of large values near zeros, see the works of~\citet[Theorem~1.2]{Kirila} and~\citet[Theorem~1.3]{BettinFazzari}, respectively.

\subsection{Overview of proof}
We begin by defining a resonator, which is a Dirichlet polynomial
\[
R(t) = R(t, N) = \sum_{n \leq N} r(n) n^{-it},
\]
where $N$ is a parameter chosen later, and $r(n)$ will be the same resonator coefficients as in~\cite{SoundararajanRes}, defined in~\eqref{equ:resonator definition}. Specifically, the coefficients $r(n)$ are chosen so that $R(t)$ takes large values when $\zeta (1/2 + it)$ takes large values. This polynomial $R(t)$ can then provide good lower bounds on the maximum via the inequality
\begin{equation}\label{equ:ratio}
\max_{T < \gamma \leq 2T} \bigl| \zeta \bigl(1/2 + i (\gamma + \delta) \bigr) \bigr| \geq  \frac{\bigl| \sum_{T < \gamma \leq 2T} \zeta \bigl(1/2 + i (\gamma + \delta) \bigr) |R(\gamma + \delta)|^2 \bigr| }{\sum_{T < \gamma \leq 2T} |R(\gamma + \delta)|^2}.
\end{equation}
Note that the sum over $\gamma$ counts multiplicity. The goal is therefore to prove an upper bound for the denominator and a lower bound for the numerator.

The denominator is straightforward to handle when $N$ is sufficiently small compared to $T$, and this is done in Proposition~\ref{p:denominator}. To evaluate the numerator, we first apply the approximate functional equation, which states that\footnote{Of course, the length depends more precisely on the value of $t$, see~\eqref{equ:AFE}} for any fixed $c \in (0,1)$, for $t \in [T,2T]$, we have 
\[
\zeta(1/2 + i t) \approx \sum_{k \leq T^c} \frac{1}{k^{1/2 + i t}} + \chi (1/2 + i t) \sum_{k \leq T^{1-c}} \frac{1}{k^{1/2 - i t}} ,
\]
where $\chi(s) = \pi^{s - \frac{1}{2}} \frac{\Gamma (\frac{1-s}{2})}{\Gamma (s/2)}$. Assuming the Riemann hypothesis, one is then led to the analysis of two sums, which are roughly of the form
\[
\sum_{\substack{k \leq T^c \\ m,n \leq N}} \frac{r(m) r(n) \sqrt{n}}{\sqrt{m}} {\biggl( \frac{m}{kn} \biggr)}^{i \delta} \sum_{T < \gamma \leq 2T} \biggl( \frac{m}{kn} \biggr)^{\rho} .
\]
and 
\[
\sum_{\substack{k \leq T^{1-c} \\ m,n \leq N}} \frac{r(m) r(n) \sqrt{n}}{k \sqrt{m}} \sum_{ T < \gamma \leq 2 T } \chi (\rho + i \delta) {\biggl( \frac{km}{n} \biggr)}^{\rho + i \delta} .
\]
To evaluate the first sum, we make use of the Landau--Gonek formula~\cite[Theorem~1]{GonekLandau} (see Zeros Result~\ref{l:lg}), which states that for $x > 1$, we have (roughly speaking, ignoring less important error terms)
\[
\sum_{T < \gamma \leq 2T} x^{\rho} \approx - \frac{T}{2 \pi} \Lambda (x) + O(x \log x T ).
\]
In this formula, the von Mangoldt function $\Lambda$ is extended to the real numbers by taking $\Lambda(x) = 0$ if $x \not \in \N$. An analogous formula holds for $x < 1$ by taking complex conjugates. When applying this formula to the first sum, we obtain an error term of the form
\[
\ll \log T \sum_{\substack{m,n \leq N \\ k \leq T^c  \\ m < kn}} \frac{r(m) r(n) n^{1/2}}{m^{1/2}} \approx T^c N \times \text{Lower order terms},
\]
and this error will only be acceptable overall so long as $T^c N \leq T$, say. The evaluation of this first sum is the content of Proposition~\ref{p:numerator1}. 

To handle the second sum, we need an analogous formula to the Landau--Gonek formula involving the $\chi$ term from the functional equation. Along these lines, we prove an unconditional result (Zeros Result~\ref{l:chi term evaluation}), which says that
\begin{equation}\label{equ:new chi result}
\sum_{T < \gamma \leq 2 T} \chi (\rho + i \delta) x^{\rho + i \delta} \approx - x \sum_{l : \, l \in (\frac{T}{2 \pi x},\frac{T}{\pi x}]} \Lambda (l) l^{- i \delta} \e ( x l ) + O(x \log T + \sqrt{T} (\log T)^2),
\end{equation}
where $\e (\alpha) \coloneqq e^{2 \pi i \alpha}$. Note that the $x=1$, $\delta = 0$ case appeared in recent work of~\citet[Theorem~4]{Pearce-Crump}, and more recently,~\citet{DurHugP-C} have independently proven a (more precise) version of this formula in the case where $\delta = 0$. The error obtained from applying this formula is of size
\[
\approx (T^{1-c} + \sqrt{T}) N \times \text{ Lower order terms}.
\]
The upshot of these error terms is that, in order to maximise the length of the resonator and get the best result possible, we should take $c = 1/2$ in the approximate functional equation, and the length of the resonator should be $N \approx T^{1/2}$. This latter choice suggests that we may be able to obtain a constant of $\frac{1}{\sqrt{2}} - \varepsilon$ in Theorem~\ref{t:main}, which would match the work of~\citet{NgExtremeDeriv}. However, in order to evaluate the resulting expression from applying~\eqref{equ:new chi result}, we need a good understanding of exponential sums over primes. To this end, we make use of the Generalised Riemann hypothesis, and the error term produced is of size $\approx T^{1 - \frac{c}{2}} N^2$. One can deduce that the optimal length for our Dirichlet polynomial is $N \approx T^{1/5}$, taking $c = 4/5$ in the approximate functional equation. The analysis of this second term is the content of Proposition~\ref{p:numerator2}.

Evaluating our two expressions, one finds that the numerator of~\eqref{equ:ratio} is of the form
\[
|\sum_{T < \gamma \leq 2T} \zeta \bigl(1/2 + i (\gamma + \delta) \bigr) |R(\gamma + \delta)|^2 | = |\mathcal{M}_1 (\delta) + \mathcal{M}_2 (\delta)| + O (E(T)),
\]
for some error term $E(T)$. One expects to obtain cancellation between $\mathcal{M}_1 (\delta)$ and $\mathcal{M}_2 (\delta)$, since we know that when $\delta = 0$, the left-hand side is zero. In particular, this implies that $\mathcal{M}_1 (0) + \mathcal{M}_2 (0) = O(E(T))$, so applying Taylor's theorem at $\delta = 0$ gives
\[
|\mathcal{M}_1 (\delta) + \mathcal{M}_2 (\delta)| = \bigl| \delta \bigl( \mathcal{M}'_1 (0) + \mathcal{M}'_2 (0) \bigr) \bigr| + O \Bigl( |\delta|^2 \sup_{|\xi| \leq |\delta|} \bigl(  |\mathcal{M}''_1 (\xi)| + |\mathcal{M}''_2 (\xi)| \bigr) \Bigr) + O (E(T)) .
\]
Since we are aiming for a lower bound on the order of magnitude, it suffices to consider only the imaginary parts of $\mathcal{M}_1' (0)$ and $\mathcal{M}_2' (0)$. The important thing that we notice is that the imaginary parts of these quantities share the same sign, so their sum does not experience cancellation. Combining lower bounds for the sizes of these terms with upper bounds for $ \mathcal{M}''_1 (\xi)$ and $\mathcal{M}''_2 (\xi)$ gives us our theorem.

We end the introduction by remarking that it seems like a challenging problem to parallel the work of~\citet{BondarenkoSeip} in our case, in particular because when we evaluate the sums over zeros we no longer have positivity. An alternative approach to proving our theorem could be to make use of recent work of~\citet{BenliElmaNg}, who prove a general result for evaluating the discrete mean value of zeros of products of the zeta function with general Dirichlet polynomials. We do not pursue this, since evaluating the expression there seems difficult in its own right. 

\subsection*{AI Declaration}
The ideas of the proof, the mathematical content, and all of the prose in this article were human-generated. (For context, a first draft of this paper was completed in August 2025.) Before submission, ChatGPT 6.0 Pro was used to proofread the paper, and the author made some adjustments accordingly. The author takes full responsibility for the work.

\subsection*{Acknowledgments}
The author would like to thank Adam Harper for many useful conversations about this problem and for comments on an earlier draft. Most of this paper was written while the author was supported by the Swinnerton-Dyer scholarship at the Warwick Mathematics Institute Centre for Doctoral Training. This project has also received funding from the European Research Council (ERC) under the European Union’s Horizon Europe programme (grant agreement No 101230920).

\section{Statement of main propositions and deduction of Theorem~\ref{t:main}}
Let $L = \sqrt{\log N \log \log N}$, where $N$ will be chosen later as a function of $T$ (specifically, we will take $N = T^{1/5-\varepsilon}$). Following~\citet{SoundararajanRes}, we let
\begin{equation}\label{equ:resonator definition}
r(p) =  
\begin{cases}
\frac{L}{\log p \sqrt{p}},& \text{ for primes } p \in \bigl[L^2, \exp ( {(\log L)}^2 ) \bigr] \\
0 ,& \text{ otherwise}.
\end{cases} ,
\end{equation}
set $r(p^{\beta}) = 0$ for any $\beta \geq 2$, and take $r(n)$ to be the multiplicative extension of this function. Recall that our resonator is then given by
\[
R(t) = R(t, N) = \sum_{n \leq N} r(n) n^{-it}.
\]
As mentioned in the introduction, to evaluate~\eqref{equ:ratio}, we will apply the approximate functional equation found in~\cite[Theorem~4.13]{Titchmarsh}, which states that for $x,y \geq 1$ such that $2 \pi x y = t$, we have
\begin{equation}\label{equ:AFE}
\zeta(1/2 + it) = \sum_{k \leq x} \frac{1}{k^{1/2 + it}} + \chi (1/2+it) \sum_{k \leq y} \frac{1}{k^{1/2 - it}} + O(x^{-1/2} \log |t|) + O(y^{-1/2}),
\end{equation}
where $\chi(s) = \pi^{s - \frac{1}{2}} \frac{\Gamma (\frac{1-s}{2})}{\Gamma (s/2)}$ is such that $|\chi(1/2 + it)| = 1$ for any $t \in \R$. The majority of the paper will be devoted to proving three propositions, which we state now. After stating them, we will quickly derive Theorem~\ref{t:main}.
\begin{proposition}[Numerator estimate 1]\label{p:numerator1}
Assume the Riemann hypothesis. Fix $c \in (0,1)$ and some small $\varepsilon > 0$, and suppose that $N \leq T^{c - \varepsilon}$, $T^{1-c}$. Then for $|\delta| \leq \frac{1}{\log T}$, we have
\[ 
\sum_{T < \gamma \leq 2T} \sum_{k \leq {(\gamma / 2 \pi)}^c} \frac{| R(\gamma + \delta) |^2}{k^{1/2 + i (\gamma + \delta)}} = \mathcal{M}_1 (\delta) + O \biggl( T (\log T)^2 {\biggl( \sum_{n \leq N} \frac{r(n)}{\sqrt{n}} \biggr)}^2 \biggr),
\]
where the error is uniform in $\delta$ and $\varepsilon$, and $\mathcal{M}_1 (\delta)$ is a twice-differentiable function satisfying
\[
\mathrm{Im} \bigl( \mathcal{M}_1' (0) \bigr) \geq c_1 T (\log T)^2 \sum_{d \leq N} {r(d)}^2 \sum_{\substack{m' \leq N/d \\ (m',d)=1}} \frac{r(m')}{\sqrt{m'}} ,
\]
for some positive constant $c_1 > 0$ depending only on $\varepsilon$, and
\[
\mathcal{M}_1'' (\xi) \ll T (\log T)^3 \sum_{d \leq N} {r(d)}^2 \sum_{\substack{m' \leq N/d \\ (m',d)=1}} \frac{r(m')}{\sqrt{m'}},
\]
uniformly for $|\xi| \leq \frac{1}{\log T}$.
\end{proposition}

\begin{proposition}[Numerator estimate 2]\label{p:numerator2}
Assume the Generalised Riemann hypothesis. Fix $c \in (0,1)$ and some small $\varepsilon > 0$, and suppose that $T^{\varepsilon} \leq N \leq T^{c/4}, T^{1-c-\varepsilon}$. Then for $|\delta| \leq \frac{1}{\log T}$, we have
\[
\sum_{T < \gamma \leq 2T} \sum_{k \leq {(\gamma / 2 \pi)}^{1-c}} \frac{\chi (1/2 + i (\gamma + \delta))}{k^{1/2 - i (\gamma + \delta)}} | R(\gamma + \delta) |^2 = \mathcal{M}_2 (\delta) + O_\varepsilon \biggl( T \prod_{p} \bigl( 1 + r(p)^2 \bigr) \biggr),
\]
where the error is uniform in $\delta$, and $\mathcal{M}_2 (\delta)$ is a twice-differentiable function satisfying
\[
\mathrm{Im} \bigl( \mathcal{M}_2' (0) \bigr) \geq  c_2 T (\log T)^2 \sum_{d \leq N} r(d)^2 \sum_{\substack{e \leq N/d \\ (e, d) = 1}} \frac{r(e)}{\sqrt{e}},
\]
for some positive constant $c_2 > 0$ depending on $\varepsilon, c$, and
\[
\mathcal{M}_2'' (\xi) \ll T (\log T)^3 \sum_{d \leq N} {r(d)}^2 \sum_{\substack{e \leq N/d \\ (e, d) = 1}} \frac{r(e)}{\sqrt{e}},
\]
uniformly for $|\xi| \leq \frac{1}{\log T}$.
\end{proposition}

\begin{xremark}
\textnormal{We expect that this result should hold in the larger range $N \leq T^{1 - c - \varepsilon}$, $T^c$. This would allow one to obtain a constant of $1/\sqrt{2}$ in place of $1/\sqrt{5}$ in Theorem~\ref{t:main}.}
\end{xremark}

\begin{proposition}[Denominator]\label{p:denominator} 
Assume the Riemann hypothesis. Suppose that $\delta \in \R$ and $\log T < N \leq \sqrt{T}$. We have
\[
\sum_{T < \gamma \leq 2T} |R(\gamma + \delta)|^2 = \bigl( 1 + o(1) \bigr) \frac{T}{2 \pi} (\log T ) \prod_{p} \Bigl( 1 + r(p)^2 \Bigr),
\]
where the $o(1)$ term goes to zero uniformly as $T \rightarrow \infty$ for $N$ in our range and for $\delta \in \R$.
\end{proposition}

\begin{proof}[Proof of Theorem~\ref{t:main}, assuming Propositions~\ref{p:numerator1},~\ref{p:numerator2}, and~\ref{p:denominator}]
Taking $x = (t/2\pi)^{4/5}$ in the approximate functional equation~\eqref{equ:AFE}, the numerator of the right hand side of~\eqref{equ:ratio} is
\[
\sum_{T < \gamma \leq 2T} \sum_{k \leq {(\frac{\gamma + \delta}{2 \pi})}^{4/5}} \frac{| R (\gamma + \delta) |^2}{k^{1/2 + i (\gamma + \delta)}} + \sum_{T < \gamma \leq 2T} \sum_{k \leq {(\frac{\gamma + \delta}{2 \pi})}^{1/5}} \frac{\chi (1/2 + i (\gamma + \delta))}{k^{1/2 - i (\gamma + \delta)}} | R (\gamma + \delta) |^2,
\]
plus an error of size $O \bigl( T^{-1/10} \sum_{T < \gamma \leq 2T} |R(\gamma + \delta)|^2 \bigr)$. When we divide through by the denominator, this error will contribute $O( T^{-1/10} )$, which will be negligible compared to our main term. Now, using the fact that $|\chi (1/2 + it)| = 1$ for all $t \in \R$, and assuming that $\delta > 0$, the contribution from $k > {(\gamma / 2 \pi)}^{1/5}$ to the second term in the above is
\[
\ll \sum_{T < \gamma \leq 2T} | R (\gamma + \delta) |^2 \sum_{{(\gamma / 2 \pi)}^{1/5} < k \leq {(\frac{\gamma + \delta}{2 \pi})}^{1/5}} \frac{1}{\sqrt{k}} \ll T^{-1/10} \sum_{T < \gamma \leq 2T} | R (\gamma + \delta) |^2 ,
\]
seeing as the inner sum over $k$ contains at most one term. Similarly, the contribution to the first sum from terms where $k \geq (\gamma / 2 \pi)^{4/5}$ satisfies the same bound. One can handle the $\delta < 0$ case similarly, and in either case we find that the numerator on the right-hand side of~\eqref{equ:ratio} is
\begin{multline*}
\sum_{T < \gamma \leq 2T} \sum_{k \leq (\gamma / 2 \pi)^{4/5}} \frac{| R(\gamma + \delta) |^2}{k^{1/2 + i (\gamma + \delta)}} + \sum_{T < \gamma \leq 2T} \sum_{k \leq (\gamma / 2 \pi)^{1/5}} \frac{\chi (1/2 + i (\gamma + \delta))}{k^{1/2 - i (\gamma + \delta)}} | R(\gamma + \delta) |^2 \\ 
+ O \biggl( T^{-1/10} \sum_{T < \gamma \leq 2T} | R (\gamma + \delta) |^2 \biggr).
\end{multline*}
We now apply Propositions~\ref{p:numerator1} and~\ref{p:numerator2} with $c=4/5$ and $N = T^{1/5 - \varepsilon}$ for some small $\varepsilon > 0$. Noting that the error term in Proposition~\ref{p:numerator2} dominates (this can be seen by completing the sum in the error from Proposition~\ref{p:numerator1} and comparing Euler products), we have
\begin{multline*}
\bigl| \sum_{T < \gamma \leq 2T} \zeta \bigl(1/2 + i (\gamma + \delta) \bigr) |R(\gamma + \delta)|^2 \bigr| = | \mathcal{M}_1 (\delta) + \mathcal{M}_2 (\delta) | \\ 
+ O \biggl( T \prod_{p} \bigl( 1 + r(p)^2 \bigr) + T^{-1/10} \sum_{T < \gamma \leq 2T} | R (\gamma + \delta) |^2 \biggr) .
\end{multline*}
where $\mathcal{M}_1 (\delta)$, $\mathcal{M}_2 (\delta)$ are as defined in the propositions. Inserting $\delta = 0$, the left-hand side is zero, so we deduce that
\[
\mathcal{M}_1 (0) + \mathcal{M}_2 (0) \ll T \prod_{p} \bigl( 1 + r(p)^2 \bigr) + T^{-1/10} \sum_{T < \gamma \leq 2T} | R (\gamma) |^2 .
\]
Therefore, Taylor expanding the sum $\mathcal{M}_1 (\delta) + \mathcal{M}_2 (\delta)$ around $\delta = 0$ to second order, we have
\begin{multline*}
\bigl| \sum_{T < \gamma \leq 2T} \zeta \bigl(1/2 + i (\gamma + \delta) \bigr) |R(\gamma + \delta)|^2 \bigr| = | \delta ( \mathcal{M}'_1 (0) + \mathcal{M}_2' (0) ) | + O \Bigl( |\delta|^2 \sup_{|\xi| \leq |\delta|} \bigl( |\mathcal{M}''_1 (\xi)| + |\mathcal{M}_2'' (\xi)|  \bigr) \Bigr) \\ 
+ O \Biggl( T \prod_{p} \bigl( 1 + r(p)^2 \bigr) + T^{-1/10} \biggl( \sum_{T < \gamma \leq 2T} | R (\gamma) |^2 + \sum_{T < \gamma \leq 2T} | R (\gamma + \delta) |^2 \biggr) \Biggr) .
\end{multline*}
We now apply Propositions~\ref{p:numerator1} and~\ref{p:numerator2} to deduce that
\[
|( \mathcal{M}'_1 (0) + \mathcal{M}_2' (0) )| \geq \bigl| \mathrm{Im} \bigl( \mathcal{M}'_1 (0) + \mathcal{M}_2' (0) \bigr) \bigr| \gg T (\log T)^2 \sum_{d \leq N} r(d)^2 \sum_{\substack{e \leq N/d \\ (e, d) = 1}} \frac{r(e)}{\sqrt{e}},
\]
and
\[
|\mathcal{M}''_1 (\xi)| + |\mathcal{M}_2'' (\xi)| \ll T (\log T)^3 \sum_{d \leq N} {r(d)}^2 \sum_{\substack{m' \leq N/d \\ (m',d)=1}} \frac{r(m')}{\sqrt{m'}} .
\]
Here we have made vital use of the fact that the imaginary parts of $\mathcal{M}_1' (0)$ and $\mathcal{M}_2' (0)$ share the same sign, so they display no cancellation. We deduce that
\begin{multline*}
\bigl| \sum_{T < \gamma \leq 2T} \zeta \bigl(1/2 + i (\gamma + \delta) \bigr) |R(\gamma + \delta)|^2 \bigr| \gg | \delta | T (\log T)^2 \sum_{d \leq N} r(d)^2 \sum_{\substack{m' \leq N/d \\ (m',d)=1}} \frac{r(m')}{\sqrt{m'}} \\  
+ O_\varepsilon \Biggl( T \prod_{p} \bigl( 1 + r(p)^2 \bigr) + T^{-1/10} \biggl( \sum_{T < \gamma \leq 2T} | R (\gamma) |^2 + \sum_{T < \gamma \leq 2T} | R (\gamma + \delta) |^2 \biggr) \Biggr) ,
\end{multline*}
uniformly for $|\delta| \leq \frac{1}{\log T \log \log T}$. Dividing through by $\sum_{T < \gamma \leq 2T} |R(\gamma + \delta)|^2$ and applying Proposition~\ref{p:denominator}, we deduce that
\[
\max_{T < \gamma \leq 2T} \bigl| \zeta \bigl(1/2 + i (\gamma + \delta) \bigr) \bigr| \gg |\delta| \biggl( \sum_{d \leq N} r(d)^2 \sum_{\substack{m' \leq N/d \\ (m',d)=1}} \frac{r(m')}{\sqrt{m'}} \biggr) \bigg/ \biggl( \prod_{p} \bigl( 1 + r(p)^2 \bigr) \biggr) + o_\varepsilon (1) ,
\]
Finally, we have
\[
\sum_{d \leq N} r(d)^2 \sum_{\substack{m' \leq N/d \\ (m',d)=1}} \frac{r(m')}{\sqrt{m'}} \geq \frac{1}{2} \prod_p \biggl( 1 + r(p)^2 + \frac{r(p)}{\sqrt{p}} \biggr), 
\]
which follows by Rankin's trick, as in the proof of the lower bound in~\cite[Theorem~2.1]{SoundararajanRes}. Evaluating this quotient of Euler products, noting that $\sum_{p} \frac{r(p)}{\sqrt{p}} = (1 + o(1)) \sqrt{ \frac{\log N}{\log \log N}}$ and recalling that $N = T^{1/5 - \varepsilon}$, we deduce that
\[
\max_{T < \gamma \leq 2T} \bigl| \zeta \bigl(1/2 + i (\gamma + \delta) \bigr) \bigr| \gg |\delta| \exp \Biggl( \biggl( 1 + o(1) \biggr) \sqrt{\frac{(1/5 - \varepsilon)\log T}{\log \log T}} \Biggr) + o_\varepsilon (1).
\]
The desired result then follows by noting that $\varepsilon$ is arbitrary and that this result is only nontrivial so long as the first term is bounded from below by a constant.
\end{proof}

\section{Tools}

To prove our propositions, we need to evaluate various sums over zeros of the Riemann zeta function. The Landau--Gonek Formula is a classical result that allows us to do this, and this is the first result that we state. The second result provides an analogue of the Landau--Gonek formula when we also introduce a twist by terms of the form $\chi(\rho + i \delta)$. As mentioned, this formula has recently been proved independently in the case $\delta = 0$ by~\citet[Theorem~5]{DurHugP-C}. The result takes some effort to prove, but follows by standard techniques (making use of contour integration, the functional equation, and stationary phase methods). The final tool that we need, Prime Number Result~\ref{l:primes in ap}, allows us to evaluate twisted sums over primes in arithmetic progressions under the Generalised Riemann hypothesis. This will be useful in evaluating the resulting expression from our application of Zeros Result~\ref{l:chi term evaluation}.

\begin{soz}[Landau--Gonek Formula]\label{l:lg}
Let $x,T > 1$. Then
\begin{multline*}
\sum_{0 < \gamma \leq T} x^{\rho} = - \frac{T}{2 \pi} \Lambda (x) + O(x \log 2xT \log \log 3x) \\
+ O \biggl( \log x \min \Bigl\{ T, \frac{x}{\langle x \rangle} \Bigr\} \biggr) + O \biggl( \log 2T \min \Bigl\{ T, \frac{1}{\log x} \Bigr\} \biggr),
\end{multline*}
where $\langle x \rangle$ denotes the distance from $x$ to the nearest prime power other than $x$ itself.
\end{soz}
\begin{proof}
This is~\cite[Theorem~1]{GonekLandau}.
\end{proof}

\begin{soz}\label{l:chi term evaluation}
Suppose that $T \geq 2$ and $| \delta | \leq \frac{1}{\log T}$. Let $A,B, x$ be such that $\frac{T}{2} \leq A \leq B \leq 10T$ and $\frac{1}{50 T} \leq x \leq \frac{T}{50}$, say. Then we have 
\[ 
\sum_{A < \gamma \leq B} \chi (\rho + i \delta) x^{\rho + i\delta} = - x \sum_{l : \, l \in (\frac{A}{2 \pi x},\frac{B}{2\pi x}]} \Lambda (l) l^{-i \delta} \e ( l x ) + O( x \log T + \sqrt{T} (\log T)^2) ,
\]
where $\e (x) \coloneqq e^{2 \pi i x}$ and the implied constant is uniform in $\delta$.
\end{soz}
\begin{xremark}
It is possible to remove a power of $\log T$ from the error term $\sqrt{T} (\log T)^2$ in the above result if we assume the stronger upper bound $x \leq T^{1 - \varepsilon}$ for some fixed $\varepsilon > 0$.
\end{xremark}
\begin{proof}
Before embarking on the proof, we recall some useful facts. First of all, we have
\begin{equation}\label{equ:chi as exponential}
\chi (s) = e^{\frac{i \pi}{4}} {\Bigl( \frac{t}{2 \pi} \Bigr)}^{1/2 - \sigma} \exp \bigl( - it \log (t/2\pi e) \bigr) \bigl( 1 + O(t^{-1}) \bigr),
\end{equation} 
uniformly for $s = \sigma + it$ with $| \sigma | \leq 2$ and $t \geq 1$. This essentially follows from Stirling's formula, as noted in~\cite[Equation~(13)]{GonekMV}, and we stress that the error term is uniform in $\sigma$ when $|\sigma|$ is bounded, as it is here. Let $\xi (s) \coloneqq \frac{1}{2} s (s-1) \pi^{-s/2} \Gamma (s/2) \zeta(s)$. This satisfies the functional equation $\xi (s) = \xi (1-s)$, and
\begin{equation}\label{equ:xi log deriv}
\frac{\xi'}{\xi} (s) = \frac{\zeta'}{\zeta} (s) + \frac{1}{2} \log (s/2) - \frac{1}{2} \log \pi + O \biggl( \frac{1}{|s|} \biggr) ,
\end{equation}
when $| \mathrm{arg} (s) | < \pi - \eta $ with fixed $\eta>0$, and $|s|>2$. Finally, for given $T \geq 2$, we construct a set $\mathcal{T} = \{ t_j : j \in \Z, j \in [\frac{T}{100}, 100T]\}$ by taking $t_j \in (j, j+1)$ such that $|t_j - \gamma| \gg \frac{1}{\log T}$ holds for all positive ordinates of the zeta function, which is possible since $N(T+1) - N(T) \ll \log T$ (where $N(T)$ denotes the number of non-trivial zeros up to height $T$). As is remarked in~\cite[Section~2]{GonekMV}, we then have
\[
\frac{\zeta'}{\zeta} (\sigma + it) \ll (\log T)^2,
\]
uniformly for $|\sigma| \leq 2$ and $t \in \mathcal{T}$. We can use this to deduce the same bound for $\frac{\xi'}{\xi} (\sigma + i t) $ by~\eqref{equ:xi log deriv}. 

To begin the proof, we choose $A', B' \in \mathcal{T}$ such that $|A'-A| \leq 1$ and $|B'-B| \leq 1$. By~\eqref{equ:chi as exponential} and the fact that $x \leq \frac{1}{50} T$, we certainly have
\[
\sum_{A < \gamma \leq B} \chi (\rho + i \delta) x^{\rho + i\delta} = \sum_{A' < \gamma \leq B'} \chi (\rho + i \delta) x^{\rho + i\delta} + O(\sqrt{T} (\log T)),
\]
so it suffices to prove the desired result with $A'$ and $B'$ in place of $A$ and $B$. Let $I$ be the rectangular contour defined by following the lines $I_1$ from $-\frac{1}{\log T} + i (B'+\delta)$ to $-\frac{1}{\log T} + i(A'+\delta)$, $I_2$ from $-\frac{1}{\log T} + i(A'+\delta)$ to $1 + \frac{1}{\log T} + i(A'+\delta)$, $I_3$ from $1 + \frac{1}{\log T} + i(A'+\delta)$ to $1 + \frac{1}{\log T} + i(B'+\delta)$, and $I_4$ from $1 + \frac{1}{\log T} + i(B'+\delta)$ to $-\frac{1}{\log T} + i(B'+\delta)$. By the residue theorem, we have
\[
\sum_{A' < \gamma \leq B'} \chi (\rho + i \delta) x^{\rho + i\delta} = \frac{1}{2 \pi i} \int_{I} \chi(s) x^{s} \frac{\xi'}{\xi} (s - i \delta) \, d s ,
\]
and splitting up the integral,
\[
\sum_{A' < \gamma \leq B'} \chi (\rho + i \delta) x^{\rho + i\delta} = \frac{1}{2 \pi i} \biggl( \int_{I_1} + \int_{I_2} + \int_{I_3} + \int_{I_4} \biggr) \chi(s) x^{s} \frac{\xi'}{\xi}(s - i \delta) \, d s .
\]
The dominant contribution will come from the left side of the contour, $I_1$, and the remainder will be shown to be small. Beginning with the contributions from the horizontal lines $I_2$ and $I_4$, we have
\begin{align*}
\biggl| \int_{I_4} \chi(s) x^{s} \frac{\xi'}{\xi} (s - i \delta) \, d s \biggr| &\leq \int_{- \frac{1}{\log T}}^{1 + \frac{1}{\log T}} x^{\sigma} |\chi (\sigma + i (B' + \delta))| \Bigl| \frac{\xi'}{\xi} (\sigma + iB') \Bigr| d \sigma \\
& \ll (\log T)^2 \int_{- \frac{1}{\log T}}^{1 + \frac{1}{\log T}} x^{\sigma} T^{1/2  - \sigma} d \sigma \ll \sqrt{T} (\log T)^2 .
\end{align*}
Here we have used the fact that $x \leq \frac{T}{50}$. The contribution from $I_2$ is handled identically and satisfies the same bound. We now show that the contribution from $I_3$ is small. Writing the line integral explicitly, we have
\[
\biggl| \int_{I_3} \chi(s) x^{s} \frac{\xi'}{\xi} (s - i \delta) \, d s \biggr| = \biggl| \int_{A'+\delta}^{B'+\delta} \chi(1 + \frac{1}{\log T} + i t) x^{1 + \frac{1}{\log T} + i t} \frac{\xi'}{\xi} (1 + \frac{1}{\log T} + i (t - \delta)) \, d t \biggr|.
\]
Applying~\eqref{equ:xi log deriv} to rewrite the $\frac{\xi'}{\xi}$ term (noting that $\log (c + i t) = \log t + i \pi / 2 + O(1/T)$ uniformly for $1/2 \leq c \leq 2$ and $t \asymp T$) and using the Dirichlet series representation of $\frac{\zeta'}{\zeta} (s)$, noting that everything converges absolutely, the integral over $I_3$ is bounded above by
\begin{multline*}
\biggl| \int_{A'+\delta}^{B'+\delta} \Bigl( \frac{1}{2} \log (t/2) + \frac{i \pi}{4} - \frac{1}{2} \log \pi + O (1/T) \Bigr) \chi (1 + \frac{1}{\log T} + it) x^{1 + \frac{1}{\log T} + it} dt \biggr| \\ 
+ \sum_{l=1}^{\infty} \frac{\Lambda (l) x}{l^{1 + \frac{1}{\log T}}} \biggl| \int_{A'+\delta}^{B'+\delta} \chi(1 + \frac{1}{\log T} + i t) \Bigl( \frac{x}{l} \Bigr)^{it} dt \biggr| + x T^{-1/2}.
\end{multline*}
Then rewriting the $\chi(1 + 1/\log T + it)$ term using~\eqref{equ:chi as exponential}, this is
\begin{multline*}
\ll x^{1 + \frac{1}{\log T}} \biggl| \int_{A'+\delta}^{B'+\delta} \Bigl( \frac{1}{2} \log (t/2) + \frac{i \pi}{4} - \frac{1}{2} \log \pi \Bigr) \Bigl( \frac{t}{2 \pi} \Bigr)^{-\frac{1}{\log T} - 1/2} \exp \Bigl( - i t \log (t /2\pi x e) \Bigr) dt \biggr| \\
+ \sum_{l=1}^{\infty} \frac{\Lambda (l) x}{l^{1 + \frac{1}{\log T}}} \biggl| \int_{A'+\delta}^{B'+\delta} \Bigl( \frac{t}{2 \pi} \Bigr)^{-\frac{1}{\log T} - 1/2} \exp \Bigl( - i t \log (t l /2\pi x e) \Bigr) dt \biggr| + x T^{-1/2} (\log T),
\end{multline*}
where we have used the fact that $\frac{\zeta'}{\zeta} (1 + \frac{1}{\log T}) \ll \log T$. We handle these integrals using the following lemma:
\begin{lemma}[Lemma~4.5 of~\cite{Titchmarsh}]
Suppose that $F \colon [a,b] \rightarrow \R$ is twice differentiable and $F''(x) \geq r > 0$ or $F''(x) \leq -r < 0$ for all $x \in [a,b]$. Suppose also that $G \colon [a,b] \rightarrow \R$ is such that $G(x)/F'(x)$ is monotonic and $|G(x)| \leq M$. Then
\[
\int_a^b G(x) e^{iF(x)} dx \ll \frac{M}{\sqrt{r}}.
\]
\end{lemma}
Applying this lemma to our integrals, we find that the first integral is $\ll \log T$ and the second integral is $\ll 1$, and we deduce that 
\[
\biggl| \int_{I_3} \chi(s) x^{s} \frac{\xi'}{\xi} (s - i \delta) \, d s \biggr| \ll x \log T,
\]
since $x \leq \frac{T}{50}$. Putting all of this together, we have found that 
\begin{equation}\label{equ:reduction to I1}
\sum_{A < \gamma \leq B} \chi (\rho + i \delta) x^{\rho + i\delta}  = \frac{1}{2 \pi i} \int_{I_1} \chi(s) x^{s} \frac{\xi'}{\xi} (s - i \delta) \, d s + O \bigl( x \log T + \sqrt{T} (\log T)^2 \bigr) .
\end{equation}
The functional equation tells us that $\xi (s) = \xi (1-s) $, from which it follows that $ \frac{\xi'}{\xi} (s) = - \frac{\xi'}{\xi} (1-s) $. Therefore, we have 
\[
\frac{1}{2 \pi i} \int_{I_1} \chi(s) x^{s} \frac{\xi'}{\xi} (s - i \delta) \, d s = - \frac{1}{2 \pi i} \int_{I_1} \chi(s) x^{s} \frac{\xi'}{\xi} (1-s + i \delta) \, d s .
\]
Applying~\eqref{equ:chi as exponential} and~\eqref{equ:xi log deriv} and writing our line integral explicitly, the above is equal to
\begin{align}\label{equ:I1 chi expanded}
&\frac{e^{\pi i/4} x^{- \frac{1}{\log T}}}{2 \pi} \int_{A}^{B} \biggl( \frac{t}{2 \pi} \biggr)^{1/2 + \frac{1}{\log T}} \exp \Bigl( - i t \log (t / 2 \pi e x) \Bigr) \frac{\zeta'}{\zeta} \Bigl( 1 + \frac{1}{\log T} - it + i \delta \Bigr) \, dt \\ 
&+ O \biggl( \int_{A}^{B} \biggl( \frac{t}{2 \pi} \biggr)^{1/2 + \frac{1}{\log T}} \exp \Bigl( - i t \log (t / 2 \pi e x) \Bigr) \Bigl( \frac{1}{2} \log (t/2) - \frac{i \pi}{4} - \frac{1}{2} \log \pi \Bigr) \, d t + \sqrt{T} (\log T)^2 \biggr) . \notag
\end{align}
Here we have removed the parts of the integral between $A, A'+\delta$ and $B, B'+\delta$ using the triangle inequality. We now apply the following lemma:
\begin{lemma}\label{l:stationary phase}
Let $r>0$ and suppose that $m \geq 0$ is a fixed integer. Then, for any $\sigma_0 > 0$, and any $T/2 \leq A \leq B \leq 10T$, we have
\begin{multline*}
\int_{A}^{B} {\biggl( \frac{t}{2 \pi} \biggr)}^{\sigma - 1/2} \exp \biggl( - it \log \Bigl( \frac{t}{2 \pi r e} \Bigr) \biggr) {\Bigl( \log \frac{t}{2 \pi} \Bigr)}^m dt \\ 
=  
\begin{cases}
2 \pi r^\sigma \e (r) e^{-\pi i /4} (\log r)^m + E(r, A, B) (\log B)^m & \text{ if } A/2 \pi < r \leq B/ 2\pi, \\
E(r, A, B) (\log B)^m & \text{ otherwise,} 
\end{cases}
\end{multline*}
uniformly for any $\sigma_0 \leq \sigma \leq 2$, where
\[
E(r,A,B) \ll B^{\sigma - 1/2} + \frac{A^{\sigma + 1/2}}{|A-2\pi r| + A^{1/2}} + \frac{B^{\sigma + 1/2}}{|B - 2 \pi r| + B^{1/2}}.
\]
\end{lemma}
\begin{proof}
Similarly to~\cite[Lemma~1]{CGGsimplezeros}, this is implicit in~\citet[Lemmas~2 and~3]{GonekMV}. Note that our result has a negative argument in the exponential, which is obtained by conjugating the result there.
\end{proof}
Seeing as $x \leq \frac{T}{50}$, it follows immediately from this lemma that the oscillatory integral in the second term in~\eqref{equ:I1 chi expanded} is $O(\sqrt{T} \log T)$. Note that this may not be the case if we allowed $x$ to be larger than $A/2\pi \geq T/4\pi$. Substituting this back into~\eqref{equ:reduction to I1}, we have shown overall that $\sum_{A < \gamma \leq B} \chi (\rho + i \delta) x^{\rho + i\delta}$ is equal to
\[
\frac{e^{\pi i/4} x^{- \frac{1}{\log T}}}{2 \pi} \int_{A}^{B} \biggl( \frac{t}{2 \pi} \biggr)^{1/2 + \frac{1}{\log T}} \exp \Bigl( - i t \log (t / 2 \pi e x) \Bigr) \frac{\zeta'}{\zeta} \Bigl( 1 + \frac{1}{\log T} - it + i \delta \Bigr) \, dt .
\]
plus an error of size $\ll  x \log T + \sqrt{T} (\log T)^2$. Expanding $\frac{\zeta'}{\zeta}$ as a Dirichlet series, this main term is equal to
\[
- \frac{e^{\pi i/4} x^{- \frac{1}{\log T}}}{2 \pi} \sum_{l = 1}^{\infty} \frac{\Lambda(l)}{l^{1 + \frac{1}{\log T} + i \delta}} \int_{A}^{B} \biggl( \frac{t}{2 \pi} \biggr)^{1/2 + \frac{1}{\log T}} \exp \Bigl( - i t \log (t / 2 \pi e l x) \Bigr) \, dt ,
\]
and by Lemma~\ref{l:stationary phase}, this is
\begin{multline*}
- x \sum_{A / 2 \pi x < l \leq B/ 2 \pi x} \Lambda(l) l^{- i \delta} \e (l x) \\
+ O \biggl( \sum_{l=1}^{\infty} \frac{\Lambda (l)}{l^{1 + \frac{1}{\log T}}} \Bigl( T^{1/2} + \frac{T^{3/2}}{|A - 2 \pi x l| + T^{1/2}} + \frac{T^{3/2}}{|B - 2 \pi x l| + T^{1/2}} \Bigr) \biggr) .
\end{multline*}
It remains to show that this final ``big Oh'' term is $\ll x \log T + \sqrt{T} (\log T)^2$. The contribution from the first term in the innermost parenthesis to the error term is 
\[
\sqrt{T} \frac{\zeta'}{\zeta} \Bigl( 1 + \frac{1}{\log T} \Bigr) \ll \sqrt{T} (\log T),
\]
owing to the simple pole of $\frac{\zeta'}{\zeta} (s)$ at $s = 1$. We will show that
\[
\sum_{l=1}^{\infty} \frac{\Lambda (l)}{l^{1 + \frac{1}{\log T}}} \frac{T^{3/2}}{(|A - 2 \pi x l| + T^{1/2})} \ll x \log T + \sqrt{T} (\log T)^2 ,
\]
and the contribution from the third term in the parenthesis can be handled identically. First of all, we split up the sum to obtain the bound
\[
\ll T \sum_{|A - 2 \pi x l | \leq \sqrt{T}} \frac{\Lambda (l)}{l^{1 + \frac{1}{\log T}}} + T^{3/2} \sum_{|A - 2 \pi x l | > \sqrt{T}} \frac{\Lambda(l)}{l^{1 + \frac{1}{\log T}}} \frac{1}{|A - 2 \pi x l|} .
\]
The first term contains $\ll \frac{\sqrt{T}}{x} + 1$ terms, and since $A \asymp T$, we have $l \asymp T/x$ over the range of summation in this first term. We deduce that this term contributes $\ll (x + \sqrt{T} ) \log T$, as desired. For the second term, we handle the contributions from $l \geq \frac{A + \sqrt{T}}{2 \pi x}$ and $l \leq \frac{A - \sqrt{T}}{2 \pi x}$ separately. The contribution from the former is
\begin{align*}
& T^{3/2} \sum_{\frac{A + \sqrt{T}}{2 \pi x} \leq l < \frac{100 T}{x}} \frac{\Lambda(l)}{l^{1 + \frac{1}{\log T}}} \frac{1}{(2 \pi x l - A)} + T^{3/2} \sum_{l \geq \frac{100 T}{x}} \frac{\Lambda(l)}{l^{1 + \frac{1}{\log T}}} \frac{1}{(2 \pi x l - A)} \\
\ll & x \sqrt{T} \sum_{\frac{A + \sqrt{T}}{2 \pi x} \leq l < \frac{100 T}{x}} \frac{\Lambda(l)}{2 \pi x l - A} + \sqrt{T} \sum_{l \geq \frac{100 T}{x}} \frac{\Lambda(l)}{l^{1 + \frac{1}{\log T}}} \ll  x \log T + \sqrt{T} (\log T)^2 .
\end{align*}
The remaining contribution from $l \leq \frac{A - \sqrt{T}}{2 \pi x}$ is handled similarly, instead choosing to split the sum at $\frac{T}{100 x}$ in this case. This completes the proof.
\end{proof}

We end this section by stating a conditional estimate on twisted sums of primes in arithmetic progressions. The proof follows by standard techniques.

\begin{pn}\label{l:primes in ap}
Assume the Generalised Riemann hypothesis. For $(a,q) = 1$, $q \leq x^{1/2}$, we have
\[
\sum_{\substack{n \leq x \\ n \equiv a \mod q}} \Lambda(n) n^{i t} = \frac{1}{\varphi (q)}\frac{x^{1 + i t}}{1 + i t} + O \bigl( (1 + |t|) x^{1/2} {(\log x)}^2 \bigr) .
\]
\end{pn}
\begin{proof}
Let $\chi = \chi_0$ denote the principal Dirichlet character modulo $q$. By orthogonality of characters, we have
\[
\sum_{\substack{n \leq x \\ n \equiv a \mod q}} \Lambda(n) n^{it} = \frac{1}{\varphi(q)} \sum_{n \leq x}  \Lambda(n) \chi_0 (n) n^{it} + \frac{1}{\varphi(q)} \sum_{\chi \neq \chi_0 \mod q} \conj{\chi} (a) \sum_{n \leq x} \Lambda(n) \chi(n) n^{it} .
\]
Assuming the Generalised Riemann hypothesis, it follows from~\cite[Theorem~13.7]{MVmultnt} and partial summation that we have
\[
\sum_{n \leq x} \Lambda(n) \chi_0 (n) n^{it} = \frac{x^{1 + it}}{1 + it} + O \bigl( (1 + |t|) x^{1/2} {(\log x)}^2 \bigr) ,
\]
and for $\chi$ a non-principal Dirichlet character modulo $q$, we have
\[
\sum_{n \leq x} \Lambda(n) \chi(n) n^{it} \ll (1 + |t|) x^{1/2} {(\log x)}^2.
\]
Inserting these formulas into the first equation proves the result.
\end{proof}

\section{Proof of Proposition~\ref{p:numerator1}}
In this section, we prove Proposition~\ref{p:numerator1}, which we restate below. Recall that $R(t) = \sum_{n \leq N} r(n) n^{-it}$, where $r(n)$ is the multiplicative function defined in~\eqref{equ:resonator definition}. As mentioned, the proof is mainly an application of the Landau--Gonek formula, Zeros Result~\ref{l:lg}.
\begin{xproposition}[\ref{p:numerator1}]
Assume the Riemann hypothesis. Fix $c \in (0,1)$ and some small $\varepsilon > 0$, and suppose that $N \leq T^{c - \varepsilon}$, $T^{1-c}$. Then for $|\delta| \leq \frac{1}{\log T}$, we have
\[ 
\sum_{T < \gamma \leq 2T} \sum_{k \leq {(\gamma / 2 \pi)}^c} \frac{| R(\gamma + \delta) |^2}{k^{1/2 + i (\gamma + \delta)}} = \mathcal{M}_1 (\delta) + O \biggl( T (\log T)^2 {\biggl( \sum_{n \leq N} \frac{r(n)}{\sqrt{n}} \biggr)}^2 \biggr),
\]
where the error is uniform in $\delta$ and $\varepsilon$, and $\mathcal{M}_1 (\delta)$ is a twice-differentiable function satisfying
\[
\mathrm{Im} \bigl( \mathcal{M}_1' (0) \bigr) \geq c_1 T (\log T)^2 \sum_{d \leq N} {r(d)}^2 \sum_{\substack{m' \leq N/d \\ (m',d)=1}} \frac{r(m')}{\sqrt{m'}} ,
\]
for some positive constant $c_1 > 0$ depending only on $\varepsilon$, and
\[
\mathcal{M}_1'' (\xi) \ll T (\log T)^3 \sum_{d \leq N} {r(d)}^2 \sum_{\substack{m' \leq N/d \\ (m',d)=1}} \frac{r(m')}{\sqrt{m'}},
\]
uniformly for $|\xi| \leq \frac{1}{\log T}$.
\end{xproposition}
\begin{proof}[Proof of Proposition~\ref{p:numerator1}]
Applying definitions and changing the order of summation, the left-hand side in our proposition is equal to
\[
\sum_{T < \gamma \leq 2T} \sum_{k \leq {(\gamma/2\pi)}^c} \frac{1}{k^{1/2 + i (\gamma + \delta)}} \sum_{m,n \leq N} r(m) r(n) m^{i (\gamma + \delta)} n^{-i (\gamma + \delta)} .
\]
Separating the terms depending on the relative sizes of $m$ and $kn$, and bringing the sum over $\gamma$ to the inside, this is
\begin{multline}
\bigl( N(2T) - N(T) \bigr) \sum_{\substack{k \leq N \\ n \leq N/k}} \frac{r(n) r(kn)}{\sqrt{k}} +  \sum_{\substack{m,n \leq N \\ k \leq {(T/2\pi)}^c \\ m < kn}} \frac{r(m) r(n) m^{i \delta}}{k^{1/2 + i \delta} n^{i \delta}} \sum_{T < \gamma \leq 2T} {\biggl( \frac{m}{kn} \biggr)}^{i \gamma} + \label{equ:num1} \\ 
\sum_{\substack{m,n \leq N \\ {(T/2\pi)}^c < k \leq (T/\pi)^c \\ m < kn}} \frac{r(m) r(n) m^{i \delta}}{k^{1/2 + i \delta} n^{i \delta}} \sum_{2 \pi k^{1/c} \leq \gamma \leq 2T} {\biggl( \frac{m}{kn} \biggr)}^{i \gamma} + \sum_{\substack{m,n \leq N \\ k \leq N \\ m > kn }} \frac{r(m) r(n) m^{i \delta}}{k^{1/2 + i \delta} n^{i \delta}} \sum_{T < \gamma \leq 2T} {\biggl( \frac{m}{kn} \biggr)}^{i \gamma},
\end{multline}
where we recall that $N(T)$ denotes the number of non-trivial zeros of the Riemann zeta function up to height $T$. Here we have used the assumption that $N \leq T^{c - \varepsilon}$, which allows us to drop the restriction $k \leq {(T/2\pi)}^c$ in the first and last terms. Note that the first term corresponds to the main term in~\cite{SoundararajanRes}. In our case, we expect the other terms to contribute significantly owing to the proximity to a zero. By the Landau--Gonek formula, Zeros Result~\ref{l:lg}, the second and third terms are
\begin{equation}\label{equ:m below kn} - \frac{T}{2 \pi} \sum_{\substack{m,n \leq N \\ k \leq {(T/2\pi)}^c \\ m < kn}} \frac{r(m) r(n) \Lambda (kn/m) m^{1/2 + i \delta}}{k^{1 +  i \delta} n^{1/2 + i \delta}} - \sum_{\substack{m,n \leq N \\ {(T/2\pi)}^c < k \leq {(T/\pi)}^c  \\ m < kn}} \Bigl( \frac{T}{\pi} - k^{1/c} \Bigr) \frac{r(m) r(n) \Lambda (kn/m) m^{1/2 + i \delta}}{k^{1 + i \delta} n^{1/2 + i \delta}} ,
\end{equation}
plus an error of size
\begin{multline*}
\ll \sum_{\substack{m,n \leq N \\ k \leq {(T/\pi)}^c  \\ m < kn}} \frac{r(m) r(n) n^{1/2}}{m^{1/2}} \log T \log \log T + \sum_{\substack{m,n \leq N \\ k \leq {(T/\pi)}^c  \\ m < kn}} \frac{r(m) r(n) m^{1/2}}{k n^{1/2}} \log T \min \Bigl\{ T , \frac{kn/m}{\langle kn/m \rangle} \Bigr\} \\ 
+ \sum_{\substack{m,n \leq N \\ k \leq {(T/\pi)}^c  \\ m < kn}} \frac{r(m) r(n) m^{1/2}}{k n^{1/2}}\log T \min \Bigl\{ T , \frac{1}{\log kn/m} \Bigr\} .
\end{multline*}
We begin by bounding these error terms. The first error term is
\[
\ll T^c N \log T \log \log T \biggl( \sum_{n \leq N} \frac{r(n)}{\sqrt{n}} \biggr)^2 ,
\]
since we are assuming that $N \leq T^{1-c}$. For the second error term, recall that $\langle x \rangle$ is the distance from $x$ to the nearest prime power other than $x$ itself. Taking this term in the minimum, and extracting the highest common factor of $m$ and $n$, we can bound the contribution from this term by
\[
\log T \sum_{d \leq N} {r(d)}^2 \sum_{\substack{m',n' \leq N/d \\ (m',n')=1 \\ (m'n', d) = 1}} \frac{r(n') r(m') n'^{1/2}}{m'^{1/2}} \sum_{k \leq {(T/\pi)}^c} \frac{1}{\langle kn'/m' \rangle}.
\]
The terms where $k$ is a multiple of $m'$ contribute 
\[
\ll T^c \log T \sum_{d \leq N} {r(d)}^2 \sum_{\substack{m',n' \leq N/d \\ (m',n')=1 \\ (m'n', d) = 1}} \frac{r(n') r(m') n'^{1/2}}{m'^{3/2}} \ll T^c N \log T {\biggl( \sum_{n \leq N} \frac{r(n)}{\sqrt{n}} \biggr)}^2 ,
\]
where, to obtain the second bound, we use the trivial bound $\frac{n'^{1/2}}{m'^{3/2}} \leq \frac{N}{d \sqrt{n'm'}}$, and then recombine the sum over $d$ with the sums over $n'$ and $m'$. For the contribution from the case where $k$ is not a multiple of $m'$, we split the sum over $k$ into intervals of length $m'$, of which there are $\ll T^c / m'$. Then lower bounding $\langle kn'/m' \rangle$ by $\| kn'/m' \|$, the distance from $kn'/m'$ to the nearest integer, we can bound the contribution from this case by 
\[
T^c \log T \sum_{d \leq N} r(d)^2 \sum_{\substack{m',n' \leq N/d \\ (m',n')=1 \\ (m'n', d) = 1}} \frac{r(n') r(m') n'^{1/2}}{m'^{3/2}} \sum_{1 \leq k < m'} \frac{1}{\| kn'/m' \|} .
\]
For $1 \leq k < m'$, the values $kn' \mod m'$ are in bijection with all nonzero residue classes modulo $m'$. Therefore, the innermost sum is $\ll m' \log m'$. Then applying the trivial bound $n'^{1/2} \leq \frac{N}{d n'^{1/2}}$ and recombining the sum over $d$ with the sums over $n'$ and $m'$ as is done above, we have the bound
\[
\ll T^c {(\log T)}^2 \sum_{d \leq N} r(d)^2 \sum_{\substack{m',n' \leq N/d \\ (m',n')=1 \\ (m'n', d) = 1}} \frac{r(n') r(m') n'^{1/2}}{m'^{1/2}} \ll T^c N {(\log T)}^2 {\biggl( \sum_{n \leq N} \frac{r(n)}{\sqrt{n}} \biggr)}^2 .
\]
Finally, using the crude bound $|\log (kn/m) |^{-1} \leq m+1$, the third error term is 
\[
\ll {(\log T)}^2 \sum_{m,n \leq N} \frac{r(m) r(n) m^{3/2}}{n^{1/2}} \ll N^2 {(\log T)}^2 {\biggl( \sum_{n \leq N} \frac{r(n)}{\sqrt{n}} \biggr)}^2 .
\]
Since we are assuming that $N \leq T^{c}$ and $N \leq T^{1-c}$, we deduce that the total error is
\[
\ll T {(\log T)}^2 {\biggl( \sum_{n \leq N} \frac{r(n)}{\sqrt{n}} \biggr)}^2 ,
\]
which is precisely the error appearing in Proposition~\ref{p:numerator1}. 

We now proceed with handling the main terms in~\eqref{equ:m below kn}. Extracting the highest common factor of $n$ and $m$, this is 
\begin{multline*}
-\frac{T}{2 \pi} \sum_{d \leq N}  {r(d)}^2 \sum_{\substack{m',n' \leq N/d \\ (m',n') = 1 \\ (n' 
m', d) = 1}} \frac{r(n') r(m') m'^{1/2 + i \delta}}{n'^{1/2 + i \delta}} \sum_{\substack{k \leq {(T/2\pi)}^c \\ m' < k n'}} \frac{\Lambda (k n'/m')}{k^{1 + i \delta}} \\ 
- \sum_{d \leq N} {r(d)}^2 \sum_{\substack{m',n' \leq N/d \\ (m',n') = 1 \\ (n' m', d) = 1}} \frac{r(n') r(m') m'^{1/2 + i \delta}}{n'^{1/2 + i \delta}} \sum_{\substack{(T/2\pi)^c < k \leq (T/\pi)^c \\ m' < k n'}} \biggl( \frac{T}{\pi} - k^{1/c} \biggr) \frac{\Lambda (k n'/m')}{k^{1 + i \delta}}.
\end{multline*}
In each sum, we only have contributions from when $k$ is a multiple of $m'$, so writing $k = m'l$, this is equal to
\begin{multline}\label{equ:LG support step}
\tilde{\mathcal{M}_1} (\delta) \coloneqq  - \frac{T}{2 \pi} \sum_{d \leq N} {r(d)}^2 \sum_{\substack{m',n' \leq N/d \\ (m',n') = 1 \\ (n' m', d) = 1}} \frac{r(n') r(m')}{n'^{1/2 + i \delta} \sqrt{m'}} \sum_{l \leq {(T/2\pi)}^c / m'} \frac{\Lambda (l n')}{l^{1 + i \delta}}  \\ 
 - \sum_{d \leq N} {r(d)}^2 \sum_{\substack{m',n' \leq N/d \\ (m',n') = 1 \\ (n' m', d) = 1}} \frac{r(n') r(m')}{n'^{1/2 + i \delta} \sqrt{m'}} \sum_{(T / 2\pi)^c / m' < l \leq (T/\pi)^c/m'} \biggl( \frac{T}{\pi} - (l m')^{1/c} \biggr) \frac{\Lambda (l n')}{l^{1 + i \delta}} .
\end{multline}
Note that, differentiating in $\delta$ and evaluating at zero, both terms here are imaginary and consist only of positive terms. Isolating the contribution from $n' = 1$ in the first term, we have
\[
\mathrm{Im} \bigl( \tilde{\mathcal{M}_1'} (0) \bigr) \geq \frac{T}{2 \pi} \sum_{d \leq N} {r(d)}^2 \sum_{\substack{m' \leq N/d \\ (m',d) = 1}} \frac{r(m')}{\sqrt{m'}} \sum_{l \leq {(T/2\pi)}^c/m'} \frac{\Lambda (l) \log l}{l} ,
\]
Seeing as $m' \leq N \leq T^{c - \varepsilon}$, the innermost sum is $\gg_\varepsilon (\log T)^2$, and so we deduce that
\begin{equation}\label{equ: tilde M1 first deriv}
\mathrm{Im} \bigl( \tilde{\mathcal{M}_1'} (0) \bigr) \geq c_1 T (\log T)^2 \sum_{d \leq N} r(d)^2 \sum_{\substack{m' \leq N/d \\ (m',d)=1}} \frac{r(m')}{\sqrt{m'}} ,
\end{equation}
for some positive constant $c_1 > 0$ depending only on $\varepsilon$. We also certainly have
\[
\tilde{\mathcal{M}}_1'' (\xi) \ll T (\log T)^2 \sum_{d \leq N} {r(d)}^2 \sum_{\substack{m',n' \leq N/d \\ (m',n') = 1 \\ (n' m', d) = 1}} \frac{r(n') r(m')}{\sqrt{n' m'}} \sum_{l \leq {(T/\pi)}^c / m'} \frac{\Lambda (l n')}{l} ,
\]
uniformly for $| \xi | \leq 1$. By considering the $\Lambda(l n')$ term, we either have that $n'=1$, or $n'$ is a prime power, and since $r(p^{\beta}) = 0$ for $\beta \geq 2$, $n'$ actually must be prime in this case. Separating into these cases, we deduce that
\[
\tilde{\mathcal{M}}_1'' (\xi) \ll T (\log T)^2 \sum_{d \leq N} r(d)^2 \sum_{\substack{m' \leq N/d \\ (m',d)=1}} \frac{r(m')}{\sqrt{m'}} \biggl( \log T + \sum_{L^2 \leq p \leq \exp ( (\log L)^2 )} \frac{r(p) \log p}{\sqrt{p}} \sum_{\substack{\beta \geq 0}} \frac{1}{p^\beta} \biggr) .
\]
uniformly for $|\xi| \leq 1$. The geometric series over $\beta$ is $\ll 1$, and using the definition of the resonator~\eqref{equ:resonator definition}, the sum over primes is certainly $\ll \log T$. We deduce that
\begin{equation}\label{equ: tilde M1 second deriv}
\tilde{\mathcal{M}}_1'' (\xi) \ll T (\log T)^3 \sum_{d \leq N} {r(d)}^2 \sum_{\substack{m' \leq N/d \\ (m',d)=1}} \frac{r(m')}{\sqrt{m'}} ,
\end{equation}
uniformly for $|\xi| \leq 1$. 

Finally, applying the Landau--Gonek formula (Zeros Result~\ref{l:lg}) to the last term in~\eqref{equ:num1}, we find that it is
\begin{multline*}
- \frac{T}{2 \pi} \sum_{\substack{m,n \leq N \\ k \leq N \\ m > kn }} \frac{r(m) r(n) \Lambda (m/kn) n^{1/2 - i \delta}}{k^{i \delta} m^{1/2 - i \delta}} + O \biggl( \log T \log \log T \sum_{\substack{m,n \leq N \\ k \leq N \\ m > kn}} \frac{r(m) r(n) \sqrt{m}}{k \sqrt{n}} \\
+ \log T \sum_{\substack{m,n \leq N \\ k \leq N \\ m > kn}} \frac{r(m) r(n) \sqrt{n}}{\sqrt{m}} \min \Bigl \{ T, \frac{m/kn}{\langle m/kn \rangle} \Bigr\} + \log T \sum_{\substack{m,n \leq N \\ k \leq N \\ m > kn}} \frac{r(m) r(n) \sqrt{n}}{\sqrt{m}} \min \Bigl \{ T, \frac{1}{\log (m/kn)} \Bigr\} \biggr).
\end{multline*}
The first error term in the parenthesis is straightforwardly
\[
\ll N (\log T)^3 \biggl( \sum_{n \leq N} \frac{r(n)}{\sqrt{n}} \biggr)^2 .
\]
For the latter two error terms, we use the facts that, since $kn < N$, we have $1/\langle m/kn \rangle \ll N$ and $1/ \log (m/kn) \ll N$ to deduce that each of these terms is
\[
N^2 {(\log T)}^2 {\biggl( \sum_{n \leq N} \frac{r(n)}{\sqrt{n}} \biggr)}^2 ,
\]
similarly to before. Since our assumptions imply that $N \leq \sqrt{T}$, these error terms are acceptable in view of Proposition~\ref{p:numerator1}.

Now for the main term, seeing as we must have $n \mid m$, we write $m = nd$, and the main term is
\[
\tilde{\mathcal{M}}_2 (\delta) \coloneqq - \frac{T}{2\pi} \sum_{\substack{n \leq N \\ d \leq N/n \\ (n,d)=1}} {r(n)}^2 \frac{r(d)}{d^{1/2 - i \delta}} \sum_{k < d} \Lambda(d/k) k^{-i \delta} .
\]
Since the resonator is supported only on square-free integers, the inner sum is $\sum_{p|d} \log p (d/p)^{-i \delta}$, so we have
\[
\tilde{\mathcal{M}}_2 (\delta) = - \frac{T}{2\pi} \sum_{\substack{n \leq N \\ d \leq N/n \\ (n,d)=1}} {r(n)}^2 \frac{r(d)}{d^{1/2}} \sum_{p \mid d} p^{i \delta} \log p .
\]
For $p \mid d$ we know that $\log p \leq (\log L)^2 \ll (\log \log T)^2$. Also using the fact that $\sum_{p \mid d} \log p = \log d$, we have
\begin{equation}\label{equ: tilde M2 first deriv}
\tilde{\mathcal{M}}_2' (0) \ll T (\log T) (\log \log T)^2 \sum_{d \leq N} {r(d)}^2 \sum_{\substack{m' \leq N/d \\ (m',d) = 1}} \frac{r(m')}{\sqrt{m'}},
\end{equation}
and 
\begin{equation}\label{equ: tilde M2 second deriv}
\tilde{\mathcal{M}}_2'' (\xi) \ll T (\log T) (\log \log T)^4 \sum_{d \leq N} {r(d)}^2 \sum_{\substack{m' \leq N/d \\ (m',d) = 1}} \frac{r(m')}{\sqrt{m'}},
\end{equation}
uniformly for $| \xi | \leq 1$. Overall, we deduce from~\eqref{equ:num1} and the preceding estimates that
\begin{multline*}
\sum_{T < \gamma \leq 2T} \sum_{k \leq (\gamma / 2 \pi)^c} \frac{| R(\gamma + \delta) |^2}{k^{1/2 + i (\gamma + \delta)}} = \bigl( N(2T) - N(T) \bigr) \sum_{\substack{k \leq N \\ n \leq N/k}} \frac{r(n) r(kn)}{\sqrt{k}} + \tilde{\mathcal{M}}_1 (\delta) + \tilde{\mathcal{M}}_2 (\delta) \\ 
+ O \Biggl( T (\log T)^2 \biggl( \sum_{n \leq N} \frac{r(n)}{\sqrt{n}} \biggr)^2 \Biggr) ,
\end{multline*}
where $\tilde{\mathcal{M}}_1 (\delta)$ satisfies~\eqref{equ: tilde M1 first deriv} and~\eqref{equ: tilde M1 second deriv}, and $\tilde{\mathcal{M}}_2 (\delta)$ satisfies~\eqref{equ: tilde M2 first deriv} and~\eqref{equ: tilde M2 second deriv}. Therefore, taking
\[
\mathcal{M}_1 (\delta) \coloneqq \bigl( N(2T) - N(T) \bigr) \sum_{\substack{k \leq N \\ n \leq N/k}} \frac{r(n) r(kn)}{\sqrt{k}} + \tilde{\mathcal{M}}_1 (\delta) + \tilde{\mathcal{M}}_2 (\delta),
\]
Proposition~\ref{p:numerator1} follows immediately.
\end{proof}

\section{Proof of Proposition~\ref{p:numerator2}}
In this section, we prove Proposition~\ref{p:numerator2}, which we again restate for convenience. The main input to prove this result is Zeros Result~\ref{l:chi term evaluation}. We also make use of Prime Number Result~\ref{l:primes in ap}, for which we use the Generalised Riemann Hypothesis.
\begin{xproposition}[\ref{p:numerator2}]
Assume the Generalised Riemann hypothesis. Fix $c \in (0,1)$ and some small $\varepsilon > 0$, and suppose that $T^{\varepsilon} \leq N \leq T^{c/4}, T^{1-c-\varepsilon}$. Then for $|\delta| \leq \frac{1}{\log T}$, we have
\[
\sum_{T < \gamma \leq 2T} \sum_{k \leq {(\gamma / 2 \pi)}^{1-c}} \frac{\chi (1/2 + i (\gamma + \delta))}{k^{1/2 - i (\gamma + \delta)}} | R(\gamma + \delta) |^2 = \mathcal{M}_2 (\delta) + O_\varepsilon \biggl( T \prod_{p} \bigl( 1 + r(p)^2 \bigr) \biggr),
\]
where the error is uniform in $\delta$, and $\mathcal{M}_2 (\delta)$ is a twice-differentiable function satisfying
\[
\mathrm{Im} \bigl( \mathcal{M}_2' (0) \bigr) \geq  c_2 T (\log T)^2 \sum_{d \leq N} r(d)^2 \sum_{\substack{e \leq N/d \\ (e, d) = 1}} \frac{r(e)}{\sqrt{e}},
\]
for some positive constant $c_2 > 0$ depending on $\varepsilon, c$, and
\[
\mathcal{M}_2'' (\xi) \ll T (\log T)^3 \sum_{d \leq N} {r(d)}^2 \sum_{\substack{e \leq N/d \\ (e, d) = 1}} \frac{r(e)}{\sqrt{e}},
\]
uniformly for $|\xi| \leq \frac{1}{\log T}$.
\end{xproposition}
\begin{proof}[Proof of Proposition~\ref{p:numerator2}]
The left-hand side in our proposition is equal to
\[
\sum_{T < \gamma \leq 2T} \sum_{n , m \leq N} \sum_{k \leq (\gamma / 2 \pi)^{1-c}} \frac{r(m) r(n)}{\sqrt{k}} \chi(1/2 + i (\gamma + \delta)) \biggl(\frac{km}{n}\biggr)^{i(\gamma + \delta)} .
\]
Bringing the sum over $\gamma$ to the inside, this is equal to
\begin{equation}\label{equ:chi term}
\begin{split}
&\sum_{m,n \leq N} r(m) r(n) \sum_{k \leq ( T/2\pi )^{1-c}} \frac{1}{\sqrt{k}} \sum_{ T < \gamma \leq 2 T } \chi (1/2 + i (\gamma + \delta)) \biggl( \frac{km}{n} \biggr)^{i (\gamma + \delta)} + \\
&\sum_{m,n \leq N} r(m) r(n) \sum_{( T/2 \pi )^{1-c} < k \leq ( T/\pi )^{1-c}} \frac{1}{\sqrt{k}} \sum_{2\pi k^{\frac{1}{1-c}} \leq \gamma \leq 2T} \chi (1/2 + i (\gamma + \delta)) \biggl( \frac{km}{n} \biggr)^{i (\gamma + \delta)} .
\end{split}
\end{equation}
Applying Zeros Result~\ref{l:chi term evaluation} to the innermost sums, we find that~\eqref{equ:chi term} is
\begin{equation*}
\begin{split}
- \sum_{k \leq {(T/2\pi)}^{1-c}} \sum_{m,n \leq N} \frac{r(m) r(n) \sqrt{m}}{\sqrt{n}} \sum_{l: \, l \in (\frac{Tn}{2 \pi k m}, \frac{Tn}{\pi k m}]} \Lambda(l) l^{-i\delta} \e \biggl( \frac{kml}{n} \biggr) \\ 
- \sum_{(T/2 \pi)^{1-c} < k \leq {(T/\pi)}^{1-c}} \sum_{m,n \leq N} \frac{r(m) r(n) \sqrt{m}}{\sqrt{n}} \sum_{l: \, l \in (\frac{k^{\frac{c}{1-c}} n}{m}, \frac{Tn}{\pi k m}]} \Lambda(l) l^{-i\delta} \e \biggl( \frac{kml}{n} \biggr),
\end{split}
\end{equation*}
plus an error of size
\[
E_1 = \bigl( \sqrt{T} (\log T)^3 + T^{1-c} \log T \bigr) \sum_{m,n \leq N} \frac{r(m) r(n) \sqrt{m}}{\sqrt{n}} \ll N (T^{1-c} + \sqrt{T}) (\log T)^3 \biggl( \sum_{n \leq N} \frac{r(n)}{\sqrt{n}} \biggr)^2 .
\]
Since we are assuming that $N \leq T^{c/4}$, this error is certainly acceptable (this can be seen by completing the above sum and comparing Euler products). For the main term, we write $m = m' d$ and $n = n' d$ where $d = (m,n)$. We then have 
\begin{multline}\label{equ:before mod n'}
- \sum_{k \leq {(T/2\pi)}^{1-c}} \sum_{d \leq N} r(d)^2 \sum_{\substack{m',n' \leq N/d \\ (m',n')=1 \\ (m'n', d) = 1}} \frac{r(m') r(n') \sqrt{m'}}{\sqrt{n'}} \sum_{l: \, l \in (\frac{Tn'}{2 \pi k m'}, \frac{Tn'}{\pi k m'}]} \Lambda(l) l^{-i\delta} \e \biggl( \frac{km'l}{n'} \biggr) \\ 
- \sum_{(T/2 \pi)^{1-c} < k \leq {(T/\pi)}^{1-c}} \sum_{d \leq N} r(d)^2 \sum_{\substack{m',n' \leq N/d \\ (m',n')=1 \\ (m'n', d) = 1}} \frac{r(m') r(n') \sqrt{m'}}{\sqrt{n'}} \sum_{l: \, l \in (\frac{k^{\frac{c}{1-c}} n'}{m'}, \frac{Tn'}{\pi k m'}]} \Lambda(l) l^{-i\delta} \e \biggl( \frac{km'l}{n'} \biggr).
\end{multline}
We now consider the residue class of $l$ modulo $n'$. We write
\[
\sum_{l: \, l \in (\frac{Tn'}{2 \pi k m'}, \frac{Tn'}{\pi k m'}]} \Lambda(l) l^{-i\delta} \e \biggl( \frac{km'l}{n'} \biggr) = \sum_{b=0}^{n'-1} \e \biggl( \frac{km'b}{n'} \biggr)  \sum_{\substack{l: \, l \in (\frac{Tn'}{2 \pi k m'}, \frac{Tn'}{\pi k m'}] \\ l \equiv b \mod n'}} \Lambda(l) l^{-i\delta} .
\]
Since the contribution from non-coprime residue classes is $\ll \sum_{d | n'} \Lambda(d) = \log n'$ the above is equal to
\[
\sum_{(b,n')=1} \e \biggl( \frac{km'b}{n'} \biggr)  \sum_{\substack{l: \, l \in (\frac{Tn'}{2 \pi k m'}, \frac{Tn'}{\pi k m'}] \\ l \equiv b \mod n'}} \Lambda(l) l^{-i\delta} + O ( \log n' ) .
\]
Applying Prime Number Result~\ref{l:primes in ap}, this is equal to
\[
\frac{1}{\varphi(n')} \frac{1}{1 - i \delta} \biggl( \Bigl( \frac{Tn'}{\pi k m'} \Bigr)^{1 - i \delta} (1 - 2^{-1+i \delta}) \biggr) \sum_{(b,n')=1} \e \biggl( \frac{km'b}{n'} \biggr) + O \biggl( \frac{\sqrt{T} n'^{3/2}}{\sqrt{k m'}} (\log T)^2 \biggr).
\]
Similarly, we have
\begin{multline*}
\sum_{l: \, l \in (\frac{k^{\frac{c}{1-c}} n'}{m'}, \frac{Tn'}{\pi k m'}]} \Lambda(l) l^{-i\delta} \e \biggl( \frac{km'l}{n'} \biggr) = \\
\frac{1}{\varphi(n')} \frac{1}{1 - i \delta} \biggl( \Bigl( \frac{Tn'}{\pi k m'} \Bigr)^{1 - i \delta} - \Bigl( \frac{k^{\frac{c}{1-c}} n'}{m'} \Bigr)^{1 - i \delta} \biggr) \sum_{(b,n')=1} \e \biggl( \frac{km'b}{n'} \biggr) + O \biggl( \frac{\sqrt{T} n'^{3/2}}{\sqrt{k m'}} (\log T)^2 \biggr).
\end{multline*}
The contribution of the ``big Oh'' terms to~\eqref{equ:before mod n'} is
\[
E_2 = T^{1 - \frac{c}{2}} {(\log T)}^2 \sum_{m,n \leq N} r(m) r(n) n \ll T^{1 - \frac{c}{2}} N^2 {(\log T)}^2 \biggl( \sum_{n \leq N} \frac{r(n)}{\sqrt{n}} \biggr)^2 .
\]
Again, since $N \leq T^{c/4}$, this error term will be dominated by the error in Proposition~\ref{p:numerator2}. To evaluate the main terms, we first note that the innermost sum, known as Ramanujan's sum, satisfies $\sum_{(b,n')=1} \e \bigl( \frac{km'b}{n'} \bigr) = \mu \bigl( n' / (k m', n') \bigr) \varphi(n') / \varphi \bigl( n' / (k m', n') \bigr) $ (see~\cite[Theorem~4.1]{MVmultnt}). Since $n'$ is square-free and coprime to $m'$, this is equal to $\mu ( n' ) \mu( (k, n') ) \varphi ( (k, n') )$. We deduce that~\eqref{equ:before mod n'} is
\begin{multline*}
- \frac{1}{1 - i \delta} \sum_{k \leq (T/2\pi)^{1-c}} \sum_{d \leq N} r(d)^2 \sum_{\substack{m',n' \leq N/d \\ (m',n')=1 \\ (m'n', d) = 1}} \frac{r(m') r(n') \sqrt{m'}}{\varphi(n') \sqrt{n'}} \\ 
\times \biggl( \Bigl( \frac{Tn'}{\pi k m'} \Bigr)^{1 - i \delta} (1 - 2^{-1+i \delta}) \biggr) \mu ( n' ) \mu( (k, n') ) \varphi ( (k, n') )  \\ 
- \frac{1}{1 - i \delta} \sum_{(T/2 \pi)^{1-c} < k \leq (T/\pi)^{1-c}} \sum_{d \leq N} r(d)^2 \sum_{\substack{m',n' \leq N/d \\ (m',n')=1 \\ (m'n', d) = 1}} \frac{r(m') r(n') \sqrt{m'}}{\varphi(n') \sqrt{n'}} \\ 
\times \biggl( \Bigl( \frac{Tn'}{\pi k m'} \Bigr)^{1 - i \delta} - \Bigl( \frac{k^{\frac{c}{1-c}} n' }{m'} \Bigr)^{1 - i \delta} \biggr) \mu ( n' ) \mu( (k, n') ) \varphi ( (k, n') ) .
\end{multline*}
Letting $n' = n'' e$ and $k = k' e$, where $e = (k,n')$ (which additionally introduces the constraints $(n'', k')=1$, and $(n'', e)=1$, where this second condition follows from the fact that $n'$ is square-free), this is
\begin{multline*}
- \biggl( \Bigl( \frac{T}{\pi} \Bigr)^{1 - i \delta} (1 - 2^{-1+i \delta}) \biggr) \frac{1}{1 - i \delta} \sum_{d \leq N} r(d)^2 \sum_{\substack{m'\leq N/d \\ (m',d)=1}} \frac{r(m')}{m'^{1/2 - i \delta}} \\
\sum_{\substack{e \leq N/d \\ (e, d m') = 1}} \frac{r(e)}{\sqrt{e}} \sum_{\substack{k' \leq (T/2\pi)^{1-c}/e}} \frac{1}{k'^{1 - i \delta}} \sum_{\substack{n'' \leq N / de \\ (n'', d e m' k')= 1}} \frac{r(n'') n''^{1/2 - i \delta} \mu (n'')}{\varphi (n'')} \\ 
- \frac{1}{1 - i \delta} \sum_{d \leq N} r(d)^2 \sum_{\substack{m' \leq N/d \\ (m',d)=1}} r(m') \sqrt{m'} \sum_{\substack{e \leq N/d \\ (e, dm') = 1}} \frac{r(e)}{\sqrt{e}} \sum_{\substack{(T/2 \pi)^{1-c} /e < k' \leq (T/\pi)^{1-c} /e}}  \\ 
\times \biggl( \Bigl( \frac{T}{\pi k' m'} \Bigr)^{1 - i \delta} - \Bigl( \frac{k'^{\frac{c}{1-c}} e^{\frac{1}{1-c}} }{m'} \Bigr)^{1 - i \delta} \biggr)  \sum_{\substack{n'' \leq N/de \\ (n'', dem'k') = 1}} \frac{r(n'') n''^{1/2 - i \delta} \mu (n'')}{\varphi(n'')} .
\end{multline*}
Applying Rankin's trick to complete the innermost sums, for any $\beta > 0$, these are equal to
\[ 
\sum_{\substack{n'' \geq 1 \\ (n'', dem'k') = 1}} \frac{r(n'') n''^{1/2 - i \delta} \mu (n'')}{\varphi(n'')} + O \biggl( \frac{d^\beta e^\beta}{N^{\beta}} \sum_{\substack{n'' \geq 1 \\ (n'', dem'k') = 1}} \frac{r(n'') n''^{1/2 + \beta}}{\varphi (n'')} \biggr)
\]
Therefore, we can complete the innermost sums at the cost of an additive error of size
\begin{align*}
E_3 & = T N^{- \beta} \log T \sum_{d \leq N} r(d)^2 d^\beta \sum_{\substack{m' \geq 1 \\ (m',d) = 1}} \frac{r(m')}{\sqrt{m'}} \sum_{\substack{e \geq 1 \\ (e,dm') = 1}} \frac{r(e) e^{\beta}}{e^{1/2}} \sum_{\substack{n'' \geq 1 \\ (n'', dem') = 1}} \frac{r(n'') n''^{1/2 + \beta}}{\varphi (n'')} \\ 
& \ll T N^{- \beta} \log T \prod_{p} \bigl( 1 + r(p)^2 p^{\beta} + 3 r(p)p^{\beta - 1/2} \bigr) .
\end{align*}
Quotienting out by $\prod_p \bigl( 1 + r(p)^2 \bigr)$ and taking $\beta = \frac{1}{(\log L)^3}$, one is able to deduce (similarly to in the proof of the lower bound of~\cite[Theorem~2.1]{SoundararajanRes}) that this is
\begin{align*}
& \ll T \log T\prod_{p} \bigl( 1 + r(p)^2 \bigr) \exp \biggl( - \beta \log N + \sum_{L^2 \leq p \leq \exp (( \log L)^2)} \frac{(p^{\beta } - 1 ) L^2}{p (\log p)^2} + O \biggl( \frac{L^2}{(\log L)^6} \biggr) \biggr) \\
& \ll T \log T\prod_{p} \bigl( 1 + r(p)^2 \bigr) \exp \Bigl( - \frac{\log N}{(\log \log N)^4} \Bigr) \ll T \prod_{p} \bigl( 1 + r(p)^2 \bigr) .
\end{align*}
Similarly, we can complete the sums over $m'$ and obtain an error of the same size. As previously mentioned, the errors $E_1$ and $E_2$ are dominated by this error, and we are left with 
\[
\mathcal{M}_2 (\delta) + O \biggl( T \prod_{p} \bigl( 1 + r(p)^2 \bigr) \biggr),
\] 
where
\begin{equation*}
\begin{split}
\mathcal{M}_2 (\delta) \coloneqq & - \sum_{d \leq N} r(d)^2 \sum_{\substack{e \leq N/d \\ (e, d) = 1}} \frac{r(e)}{\sqrt{e}} 
\sum_{\substack{k' \leq (T/2\pi)^{1-c}/e}} g_1 (\delta) \\
& - \sum_{d \leq N} r(d)^2 \sum_{\substack{e \leq N/d \\ (e, d) = 1}} \frac{r(e)}{\sqrt{e}} \sum_{\substack{(T/2 \pi)^{1-c} /e < k' \leq (T/\pi)^{1-c} /e}} g_2 (\delta) ,
\end{split}
\end{equation*}
and
\begin{align*}
g_1 (\delta) &\coloneqq \biggl( \frac{T}{\pi k'} \biggr)^{1 - i \delta} \frac{1 - 2^{-1+i \delta}}{1 - i \delta} \prod_{p \nmid dek'} \biggl( 1 + \frac{r(p)}{p^{1/2 - i \delta}} - \frac{r(p) p^{1/2 - i \delta}}{p-1}\biggr) \prod_{\substack{p \nmid d e \\ p \mid k'}} \biggl( 1 + \frac{r(p)}{p^{1/2 - i \delta}} \biggr), \\
g_2 (\delta) &\coloneqq \frac{1}{1 - i \delta}  \biggl( \Bigl( \frac{T}{\pi k'} \Bigr)^{1 - i \delta} - \bigl( k'^{\frac{c}{1-c}} e^{\frac{1}{1-c}} \bigr)^{1 - i \delta} \biggr) \prod_{p \nmid dek'} \biggl( 1 + \frac{r(p)}{p^{1/2 - i \delta}} - \frac{r(p) p^{1/2 - i \delta}}{p-1}\biggr) \prod_{\substack{p \nmid de \\ p \mid k'}} \biggl( 1 + \frac{r(p)}{p^{1/2 - i \delta}} \biggr).
\end{align*}
Here we have made use of the fact that 
\[
\sum_{\substack{m' \geq 1 \\ (m',d e)=1}} \frac{r(m')}{m'^{1/2 - i \delta}} \sum_{\substack{n'' \geq 1 \\ (n'', dem'k') = 1}} \frac{r(n'') n''^{1/2 - i \delta} \mu (n'')}{\varphi(n'')} = \prod_{p \nmid dek'} \biggl( 1 + \frac{r(p)}{p^{1/2 - i \delta}} - \frac{r(p) p^{1/2 - i \delta}}{p-1}\biggr) \prod_{\substack{p \nmid de \\ p \mid k'}} \biggl( 1 + \frac{r(p)}{p^{1/2 - i \delta}} \biggr) .
\]
Of course, $g_1$ and $g_2$ depend on all $d,e, k', T$ in addition to $\delta$, but to ease notation, we suppress the dependence on these variables. We now consider $\mathrm{Im} ( \mathcal{M}_2 ' (0) )$ and $\mathcal{M}_2 '' (\xi)$ for $|\xi| \leq 1 $, and we will see that the main contribution comes from the $g_1$ term. We now state two derivative estimates for the Euler product part. By taking logarithmic derivatives, setting
\[
S(\delta) \coloneqq i \sum_{p \nmid dek'} \frac{ (\log p) r(p) \bigl( p^{-1/2+i\delta} + p^{1/2 - i \delta} (p-1)^{-1} \bigr)}{1 + r(p) p^{-1/2+i\delta} - r(p) p^{1/2-i\delta} (p-1)^{-1}} + i \sum_{p \mid k', p \nmid de} \frac{(\log p) r(p) p^{-1/2 + i \delta}}{1 + r(p) p^{-1/2 + i \delta}}.
\]
we have
\[
\frac{g_1'(\delta)}{g_1(\delta)} = - i \log \biggl( \frac{T}{\pi k'} \biggr) + \frac{i}{1 - i \delta} - \frac{i \log 2}{2^{1 - i \delta} - 1} + S (\delta). 
\]
and
\[
\frac{g_2'(\delta)}{g_2 (\delta)} = - i \log \biggl( \frac{T}{\pi k'} \biggr) + \frac{i}{1 - i \delta} - i \frac{\log \bigl( T / \pi (k' e)^{1/(1-c)} \bigr)}{\bigl( T / \pi (k' e)^{1/(1-c)} \bigr)^{1 - i \delta} - 1} + S(\delta).
\]
In the case where $k' = (T/\pi)^{1-c}/e$, this is undefined, but in such a case we have $g_2 (\delta) \equiv 0$, so this does not cause any issues in the subsequent calculations. A short calculation shows that
\[
S(\delta) \ll \sum_{L^2 \leq p \leq \exp ((\log L)^2)} \frac{(\log p) r(p)}{\sqrt{p}} \ll L \log \log L \ll (\log T)^{2/3},
\]
say, where we have used the facts that $L = \sqrt{\log N \log \log N}$ and $N \leq T^{c/4}$, and a slightly longer calculation shows that
\[
S'(\delta) \ll \sum_{L^2 \leq p \leq \exp ((\log L)^2)} \frac{(\log p)^2 r(p)} {\sqrt{p}} \ll (\log T)^{2/3} ,
\]
say. Note that these calculations hold with room to spare, and we could tolerate even worse bounds here. By considering the logarithmic derivatives at zero, since the partial Euler products in $g_1$ and $g_2$ are positive and bounded away from zero at $\delta = 0$, we deduce that
\[
\mathrm{Im} \bigl( g_1 '(0) \bigr) \leq - c_1 \frac{T \log T}{k'} , \quad \mathrm{Im} \bigl( g_2' (0) \bigr) \leq 0.
\]
Furthermore, using the fact that $g'' ( \delta ) = g'(\delta)^2/g(\delta) + g(\delta) \frac{d}{d \delta} (g'(\delta) / g(\delta))$ and the fact that $\prod_{p \nmid dek'} \bigl( 1 + \frac{r(p)}{p^{1/2 - i \delta}} - \frac{r(p) p^{1/2 - i \delta}}{p-1}\bigr) \ll 1$ uniformly for $\delta \in \R$, we also have
\[
g_1 ''(\delta) \ll \frac{T (\log T)^2}{k'} \prod_{p \mid k'} \biggl( 1 + \frac{r(p)}{\sqrt{p}} \biggr) , \quad \quad g_2'' (\delta) \ll \frac{T (\log T)^2}{k'} \prod_{p \mid k'} \biggl( 1 + \frac{r(p)}{\sqrt{p}} \biggr) .
\]
uniformly in $\delta \in \R$ and $k', d, e$ in the respective ranges of summation. From these estimates, we deduce that
\[
\mathrm{Im} \bigl( \mathcal{M}_2' (0) \bigr) \geq c_1 T (\log T) \sum_{d \leq N} r(d)^2 \sum_{\substack{e \leq N/d \\ (e, d) = 1}} \frac{r(e)}{\sqrt{e}} \sum_{\substack{k' \leq (T/2\pi)^{1-c}/e}} \frac{1}{k'} ,
\]
and subsequently using the fact that $N \leq T^{1-c-\varepsilon}$, we have
\[
\mathrm{Im} \bigl( \mathcal{M}_2' (0) \bigr) \geq c' T (\log T)^2 \sum_{d \leq N} r(d)^2 \sum_{\substack{e \leq N/d \\ (e, d) = 1}} \frac{r(e)}{\sqrt{e}},
\]
for some constant $c' > 0$ depending on $\varepsilon > 0$. Finally, we have the bound
\[
\mathcal{M}_2'' (\xi) \ll T (\log T)^2 \sum_{d \leq N} r(d)^2 \sum_{\substack{e \leq N/d \\ (e, d) = 1}} \frac{r(e)}{\sqrt{e}} \sum_{k' \leq (T/\pi)^{1-c}/e} \frac{1}{k'} \prod_{p \mid k'} \biggl( 1 + \frac{r(p)}{\sqrt{p}} \biggr).
\]
By expanding the product and changing order of summation, we have
\[
\sum_{k' \leq (T/\pi)^{1-c}/e} \frac{1}{k'} \prod_{p \mid k'} \biggl( 1 + \frac{r(p)}{\sqrt{p}} \biggr) \ll \sum_{l \leq T} \frac{r(l)}{\sqrt{l}} \sum_{\substack{k' \leq T \\ l \mid k'}} \frac{1}{k'} \ll \log T \sum_{l} \frac{r(l)}{l^{3/2}} \ll \log T,
\]
by a short calculation using the Euler product. We deduce that
\[
\mathcal{M}_2'' (\xi) \ll T (\log T)^3 \sum_{d \leq N} r(d)^2 \sum_{\substack{e \leq N/d \\ (e, d) = 1}} \frac{r(e)}{\sqrt{e}}.
\]
uniformly for $|\xi| \leq \frac{1}{\log T}$, as required.
\end{proof}
\section{Proof of Proposition~\ref{p:denominator}}
In this section, we prove Proposition~\ref{p:denominator}, which we recall now. As with Proposition~\ref{p:numerator1}, this follows quite quickly from the Landau--Gonek formula, Zeros Result~\ref{l:lg}.
\begin{xproposition}[\ref{p:denominator}]
Assume the Riemann hypothesis. Suppose that $\delta \in \R$ and $\log T < N \leq \sqrt{T}$. We have
\[
\sum_{T < \gamma \leq 2T} |R(\gamma + \delta)|^2 = \bigl( 1 + o(1) \bigr) \frac{T}{2 \pi} (\log T ) \prod_{p} \Bigl( 1 + r(p)^2 \Bigr),
\]
where the $o(1)$ term goes to zero uniformly as $T \rightarrow \infty$ for $N$ in our range and for $\delta \in \R$.
\end{xproposition}
\begin{proof}[Proof of Proposition~\ref{p:denominator}]
Expanding out, we have
\[
\sum_{T < \gamma \leq 2T} |R(\gamma + \delta)|^2 = \sum_{m,n \leq N} \frac{r(m) r(n) m^{i\delta}}{ n^{i\delta}} \sum_{T < \gamma \leq 2T}  \biggl( \frac{m}{n} \biggr)^{i \gamma},
\]
which is equal to
\begin{equation}\label{equ:denom1}
\bigl( N(2T) - N(T) \bigr) \sum_{n \leq N} {r(n)}^2 + 2 \mathrm{Re} \biggl( \sum_{n < m \leq N} \frac{r(m) r(n) m^{i \delta}}{n^{i \delta}} \sum_{T < \gamma \leq 2T} \biggl( \frac{m}{n} \biggr)^{i \gamma} \biggr) .
\end{equation}
By the Landau--Gonek formula (Zeros Result~\ref{l:lg}), for $m>n$, under the Riemann hypothesis, we have
\begin{multline*}
\sum_{T < \gamma \leq 2T}  {\biggl( \frac{m}{n} \biggr)}^{i \gamma} = -\frac{T}{2 \pi} \biggl( \frac{n}{m} \biggr)^{1/2} \Lambda \biggl( \frac{m}{n} \biggr) + O \biggl( {\biggl( \frac{m}{n} \biggr)}^{1/2} \log T \log \log T  \biggr) \\
+ O \biggl( \biggl( \frac{n}{m} \biggr)^{1/2} \log T \min \biggl\{ T, \frac{m/n}{\langle m/n \rangle} \biggr\} \biggr) + O \biggl( {\biggl( \frac{n}{m} \biggr)}^{1/2} \log 2T \min \biggl\{ T, \frac{1}{\log ( m/n )} \biggr\} \biggr) .
\end{multline*}
Therefore, the second term in~\eqref{equ:denom1} is
\begin{equation}\label{equ:denomerror}
2 \mathrm{Re} \biggl( \sum_{n < m \leq N} \frac{r(m) r(n) m^{i \delta}}{n^{i \delta}} \sum_{T < \gamma \leq 2T} \biggl( \frac{m}{n} \biggr)^{i \gamma} \biggr) \ll E_1 + E_2 + E_3 + E_4, 
\end{equation}
where
\begin{align*}
E_1 &= \frac{T}{2 \pi} \sum_{n < m \leq N} \frac{r(m) r(n) \Lambda(m/n) \sqrt{n}}{\sqrt{m}} , \\
E_2 &= \log T \log \log T \sum_{m \leq N} r(m) \sqrt{m} \sum_{n < m} \frac{r(n)}{\sqrt{n}} , \\
E_3 &= \log T \sum_{m \leq N} r(m) \sqrt{m} \sum_{n < m} \frac{r(n)}{\sqrt{n}\langle m/n \rangle} ,  \\
E_4 &= \log T \sum_{m \leq N} \frac{r(m)}{\sqrt{m}} \sum_{n < m} \frac{r(n) \sqrt{n}}{\log (m/n)} .
\end{align*}
We will find that each term here is relatively small compared to the first term in~\eqref{equ:denom1}. First, we have
\[
E_1 \ll T \sum_{d \leq N} \frac{\Lambda(d) r(d)}{\sqrt{d}} \sum_{\substack{n \leq N/d \\ (d,n)=1}} r(n)^2 = T \sum_{p \in [ L^2, \exp ( {(\log L)}^2 )]} \frac{L}{p} \sum_{\substack{n \leq N/p \\ p \nmid n}} r(n)^2 .
\]
Hence
\[
E_1 \ll T L \log \log L \sum_{n \leq N} {r(n)}^2 \ll T (\log T)^{2/3} \sum_{n \leq N} {r(n)}^2 ,
\]
where we recall that $L = \sqrt{\log N \log \log N}$. For $E_2$, we have the straightforward upper bound
\[
E_2 \ll N \log T \log \log T {\biggl( \sum_{n \leq N} \frac{r(n)}{\sqrt{n}} \biggr)}^2.
\]
We handle $E_3$ crudely. Recall that $\langle x \rangle$ is the distance from $x$ to the nearest prime power other than $x$ itself. Since $\langle m/n \rangle \geq 1/N$, we have
\[
E_3 \ll N \log T \sum_{m \leq N} r(m) \sqrt{m} \sum_{n < m} \frac{r(n)}{\sqrt{n}} \ll N^2 \log T {\biggl( \sum_{n \leq N} \frac{r(n)}{\sqrt{n}} \biggr)}^2 .
\]
One could substantially improve this bound, but since $N = \sqrt{T}$ is a natural barrier in our problem, it is not necessary to pursue any improvements here. Similarly, seeing as $\log (m/n) \gg 1/N$ for $n < m \leq N$, we have 
\[
E_4 \ll N \log T \sum_{m \leq N} \frac{r(m)}{\sqrt{m}} \sum_{n < m} r(n) \sqrt{n} \ll N^2 \log T {\biggl( \sum_{n \leq N} \frac{r(n)}{\sqrt{n}} \biggr)}^2 .
\]
Inserting these estimates into~\eqref{equ:denomerror}, we have 
\begin{multline}\label{equ:R^2 before completion}
\sum_{T < \gamma \leq 2T} |R(\gamma + \delta)|^2 = \bigl( N(2T) - N(T) \bigr) \sum_{n \leq N} r(n)^2 \\ 
+ O \biggl( T (\log T)^{2/3} \sum_{n \leq N} {r(n)}^2 + N^2 \log T {\biggl( \sum_{n \leq N} \frac{r(n)}{\sqrt{n}} \biggr)}^2 \biggr),
\end{multline}
where the implied constant does not depend on $\delta$. By Rankin's trick, for any $\sigma > 0$, we have 
\[
\sum_{n \leq N} r(n)^2 = \prod_{p} \Bigl( 1 + r(p)^2 \Bigr) + O \biggl( N^{-\sigma} \prod_{p} \Bigl( 1 + r(p)^2 p^{\sigma} \Bigr) \biggr).
\]
Taking $\sigma = \frac{1}{(\log L)^3}$ (similarly to as is done in the previous section) and using the resonator coefficients~\eqref{equ:resonator definition}, the error term is
\begin{align*}
& \ll N^{-\sigma} \prod_{p} \Bigl( 1 + r(p)^2 \Bigr) \prod_{L^2 \leq p \leq \exp ((\log L)^2)} \biggl( 1 + \frac{(p^{\sigma}-1) L^2}{p (\log p)^2} \biggr) \\ 
&\ll \exp \Bigl( - \frac{\log N}{(\log \log N)^4} \Bigr) \prod_{p} \Bigl( 1 + r(p)^2 \Bigr).
\end{align*}
Inserting this bound into~\eqref{equ:R^2 before completion} and applying the Riemann--von Mangoldt formula to obtain $N(2T) - N(T) = \frac{T}{2 \pi} \log T + O(T)$ (see~\cite[Corollary~14.3]{MVmultnt}), we have
\[
\sum_{T < \gamma \leq 2T} |R(\gamma + \delta)|^2 = \bigl( 1 + o(1) \bigr)\frac{T }{2\pi}(\log T ) \prod_{p} \Bigl( 1 + r(p)^2 \Bigr)
+ O \biggl(N^2 \log T {\biggl( \sum_{n \leq N} \frac{r(n)}{\sqrt{n}} \biggr)}^2 \biggr),
\]
for some $o(1)$ term that goes to zero uniformly for $N$ in our range. Completing the sum in the error term and applying the bound $N \leq \sqrt{T}$, the error is
\[
\ll T \log T \prod_{p} {\Bigl( 1 + 2\frac{r(p)}{\sqrt{p}} + \frac{r(p)^2}{p} \Bigr)} .
\]
It follows from a straightforward calculation with the resonator coefficients~\eqref{equ:resonator definition} that the first term dominates, thus completing the proof of the proposition.
\end{proof}

\subsubsection*{Rights Retention}
For the purpose of open access, the author has applied a Creative Commons Attribution (CC-BY) licence to any Author Accepted Manuscript version arising from this submission.

\printbibliography
\end{document}